\documentclass[12pt]{amsart}

\usepackage[left=1.2in, right=1.2in]{geometry}

\usepackage{selectp}
\usepackage[normalem]{ulem}
\usepackage{float}
\newcommand{\wPhi}{{\widehat \Phi}}

\usepackage{amsmath,bbold,mathrsfs,amscd,lineno,hyperref,amsthm}
\usepackage{mathtools,afterpage}
\usepackage{tikz}
\usepackage{mathrsfs}
\usepackage{yfonts,amsbsy} %mathabx
\usepackage{graphicx}

\usepackage{amsfonts,subcaption}
\usepackage{amssymb}
\usepackage{enumitem}
\usepackage{verbatim}
\usepackage[textsize=small]{todonotes}

\usepackage{tipa}

\usepackage[utf8]{inputenc}

\usetikzlibrary{matrix, patterns,snakes,calc}
\usetikzlibrary{math,arrows,shapes}

\newcommand{\tot}{{\operatorname{tot}}}
\newcommand{\pol}{{\mathbb p}}

\newcommand{\hor}{{\mathrm {hor}}}
\newcommand{\ver}{{\mathrm {ver}}}

\newcommand{\hide}[1]{}

\everymath{\displaystyle}

\usepackage{xcolor}

\newcounter{reminder}

\newcommand{\Width}{{\mathcal W}}

\newcommand\LL{{\mathcal L}}

\makeatletter
\newcommand{\setword}[2]{
  \phantomsection
  #1\def\@currentlabel{\unexpanded{#1}}\label{#2}%
}

\newcommand\MM{\mathcal{M}}

\newcommand\HH{\mathcal{H}}

\renewcommand{\bmod}{ {\operatorname{mod}^+}}

\newcommand\XX{\mathcal{X}}

\newcommand\Mol{\mathfrak M}

\newcommand{\wZ}{{\widehat Z}}

\newcommand{\bU}{{\mathbf U}}
\newcommand{\bV}{{\mathbf V}}

\newcommand{\pp}{\mathfrak{p}}

\renewcommand{\aa}{\mathfrak{a}}
\newcommand{\bb}{{\mathbf b}}

\newcommand{\qq}{\mathfrak{q}}

\newcommand{\nn}{\mathfrak{n}}

\newcommand\WW{\mathcal{W}}

\newcommand\DD{\mathcal{D}}

\newcommand{\wC}{\widehat{\mathbb{C}}}
\newcommand{\C}{\mathbb{C}}
\newcommand{\Q}{\mathbb{Q}}
\newcommand{\R}{\mathbb{R}}

\DeclareFontFamily{U}{mathb}{\hyphenchar\font45}
\DeclareFontShape{U}{mathb}{m}{n}{ <5> <6> <7> <8> <9> <10> gen * mathb <10.95> mathb10 <12> <14.4> <17.28> <20.74> <24.88> mathb12 }{}
\DeclareSymbolFont{mathb}{U}{mathb}{m}{n}
\DeclareFontSubstitution{U}{mathb}{m}{n}
\DeclareMathSymbol{\selfmap}{3}{mathb}{"FD}

\newcommand{\Z}{\mathbb{Z}}

\newtheorem{thm}{Theorem}[section]

\newtheorem{mainthm:bounds}[thm]{Uniform Bounds Theorem}

\newtheorem{mainthm:geom_limits}[thm]{Geometric Limit Theorem}

\newtheorem{mainthm:sector_bounds}[thm]{Sector Bounds Theorem}
\newtheorem{mainthm:radial_str}[thm]{Star-Like Theorem}
\newtheorem{mainthm:psi_ql}[thm]{QL Siegel bounds Theorem}

\theoremstyle{remark}

\numberwithin{equation}{section}

\def\be{\begin{equation}}

\def\msk{\medskip}

\newcommand{\filled}{{\mathfrak {K} }}
\newcommand{\diam}{\operatorname{diam}}
\newcommand{\dist}{\operatorname{dist}}

\renewcommand{\mod}{\operatorname{mod}}

\newcommand{\Lam} {{\Lambda}}

\newcommand{\RN}[1]{\MakeUppercase{\romannumeral#1}}%

\DeclareFontFamily{U}{mathb}{\hyphenchar\font45}
\DeclareFontShape{U}{mathb}{m}{n}{ <5> <6> <7> <8> <9> <10> gen * mathb <10.95> mathb10 <12> <14.4> <17.28> <20.74> <24.88> mathb12 }{}
\DeclareSymbolFont{mathb}{U}{mathb}{m}{n}
\DeclareFontSubstitution{U}{mathb}{m}{n}
\DeclareMathSymbol{\righttoleftarrow}{3}{mathb}{"FD}

\newcommand{\bush}{{\mathfrak B }}

\begin{document}

\title[Renormalization and MLC]{Dynamical Renormalization and MLC} 

\author{Dzmitry  Dudko,  Jeremy Kahn and Mikhail  Lyubich}

\begin{abstract}   In this Note we outline
our 35 years long program on the MLC Conjecture
to which we are now putting final touches.
  We view it as part of 
  a general Dynamical Renormalization Theory in complex dimension one. 

  Our  results are obtained in  the Near-Degenerate Regime, initiated 20 years ago, that provides \emph{uniform a priori} bounds (precompactness of renormalizations)
  over \emph{all} combinatorics in the Mandelbrot set. We recognize seven cases; each has its own history and deals with particular dynamical patterns. The first two cases
  ({\em bounded primitive} and {\em puzzle}) were settled in the 2000s \cite{K06,KL09b}. 
  The next two cases ({\em bounded satellite} and {\em neutral}) were settled around 2020
  \cite{DLy22,DLy26b}
  (with two supplements \cite{DLy26a,DLL25} to  the latter, 
  one of which is developed jointly with Yusheng Luo). 
  The molecule   case ({\em general satellite  unified with neutral}) 
  away from the cauliflower is the subject of~\cite{DLy26c}.

  Finally, the {\em primitive  near molecule} case is the subject of \emph{virtual renormalization} \cite{DKL25} and~\cite{DKKLL}, 
  where the latter case ({\em primitive near neutral}) 
  is currently being treated jointly with Alex Kapiamba and Willie Rush Lim. In \S \ref{ss:Step7} we will indicate our strategy of
  how to deal with the  final subtleties of this scenario. 
   
  The general molecule case that incorporates a cauliflower neighborhood 
  is obtained by combining the above ingredients (see \S \ref{sss:unif.molec}). 

   Altogether, these renormalization schemes control all dynamically relevant scales of the Mandelbrot set
    in all locations. 
    It implies Combinatorial Rigidity, which is equivalent to MLC (see \S \ref{rigidity sec}), 
  and provides a foundation for a complete Renormalization Theory in complex dimension one.  
  
\end{abstract}
\maketitle

\setcounter{tocdepth}{1}
\tableofcontents

\section{Road to MLC}\label{s:MLC.road}

The MLC Conjecture was put forward by Douady and Hubbard in the mid-1980s \cite{DH:Orsay}.
Among important consequences, it would lead to a precise topological model for the 
Mandelbrot set and to Density of Hyperbolicity in the complex quadratic family. 
Soon afterwards, this conjecture was interpreted as a \emph{Combinatorial Rigidity} Problem
tightly linked to the Mostow-Thurston Rigidity in Hyperbolic Geometry.

The first breakthrough in MLC was made by Yoccoz circa 1990
who proved it for all parameters that are not infinitely quadratic-like (``ql") renormalizable
(see \cite{Hub93}).
This linked MLC tightly to the Complex Renormalization Theory 
that was intensely developed at that time by Dennis Sullivan (see \cite{Sul92}).
It  raised the significance of MLC even higher:
indeed, it was recognized as the central open problem in contemporary Holomorphic Dynamics. 

In the mid-1990s, the third author of this Note set up %proposed 
a general framework for proving MLC~\cite{Lyu97}. It consists of two phases. The first establishes \emph{a priori bounds}: the \emph{first return maps} to small neighborhoods (``\emph{scales}'') of special points form a \emph{precompact} family. 
The second is the \emph{rigidity} phase: quasiconformal (``qc'') control at all scales is derived from the \emph{a priori} bounds; this yields MLC in the form of Combinatorial Rigidity. In~\cite{Lyu97}, this strategy was carried out for a certain class of infinitely ql renormalizable maps (high type satisfying the Secondary Limb Condition).
The key feature of the picture was the {\em puzzle (generalized ql) renormalization scheme along the Principal Nest} 
that provided control of {\em intermediate scales,} between two quadratic-like renormalization levels.  
This work laid a base for the {\em Regular or Stochastic Dichotomy}
that provides a complete probabilistic  picture of dynamics in the Logistic Family \cite{L02}.

The central role of \emph{a priori} bounds towards MLC was already apparent in~\cite{Lyu97}. It was also known by then that the particular form of \emph{a priori} bounds used in the quadratic-like renormalization  \emph{fails} in various near-neutral cases. The most significant manifestation 
of this fact is the \emph{non-JLC phenomenon}: the existence of quadratic polynomials with \emph{non}-Locally Connected Julia sets.

A deep breakthrough into the non-JLC Category occurred in the mid-2000s 
in a fundamental work by Inou and Shishikura~\cite{IS} 
 who established {\em sectorial a priori bounds}
and hyperbolicity of the {\em Near-Parabolic Renormalization}. 
Many important applications followed,
including constructing first examples of Julia sets of positive area  \cite{BC12,AL22}
and providing a semi-global topological model for neutral  dynamics of high type
(see \cite{SY24,Che25}).
Still,  there was a downside: the theory was perturbative and was not easily amenable to generalization.

In the mid-2000s the second author of this Note introduced to the area  the
{\em Near-Degenerate Regime} \cite{K06} as a machinery to establish \emph{a priori} bounds. This  
was inspired by Thurston's work on postcritically finite rational maps in the 1980s. 
In  the follow-up work on the Near-Degenerate regime in the late 2000s, the second and third authors established MLC for ql-combinatorics that are ``definitely away'' from the \emph{main Molecule} of the Mandelbrot set. At that time, the theory could not handle the zero-entropy setting (e.g., the non-JLC Category) arising on the main Molecule, and its development halted for more than a decade.

The Near-Degenerate Regime in the \emph{zero-entropy setting} was developed %introduced 
by the first and third authors in \cite{DLy22} in the late 2010s yielding %by developing 
\emph{pseudo-Siegel} bounds for \emph{all} neutral quadratic polynomials. This work was inspired by earlier work by the authors, together with Nikita Selinger, on 
{\em Pacman Renormalization}~\cite{DLS}, 
which established the hyperbolicity of periodic-type Siegel renormalization.

\begin{figure}[t]  \centering
   \includegraphics[width=14cm,trim={0 10 0 8}, clip]{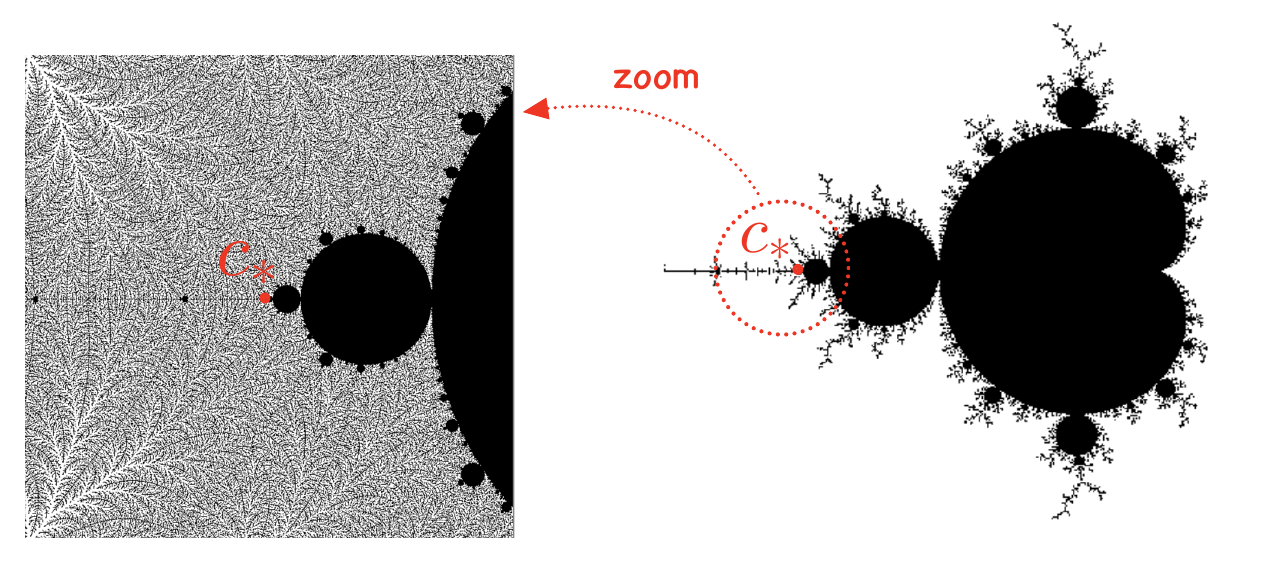}
   \caption{The universality of the Mandelbrot set at the period-doubling Feigenbaum parameter $c_*$. This was discovered 50 years ago, marking the beginning of Dynamical Renormalization; see~Item\ref{item:intro.1} in~\S\ref{s:MLC.road}.}
   \label{Fig:Feigenb.par}
\end{figure}

A key idea in \cite{DLy22} is to construct \emph{almost-invariant} pseudo-Siegel disks enclosing the postcritical sets and hiding non-JLC issues. This was followed by~\cite{DLy26b} (announced in 2021) establishing MLC for all bounded-type parameters, including the classical period-doubling Feigenbaum parameter (Figure~\ref{Fig:Feigenb.par}). 

\medskip
In the subsequent research, MLC-related questions were addressed as follows:
 \begin{enumerate}[label=\text{(\roman*)},font=\normalfont,leftmargin=*]
    \item\label{item:intro.a}  In~\cite{KKL26}, jointly with Alex Kapiamba, the Near-Degenerate regime was 
      developed for {\em parabolically bounded primitive renormalization},
      see~\S\ref{ss:ndr.unbounded}.
     A geometric foundation for this result was a  {\em Uniform Thin-Thick Decomposition}
      for \emph{unbounded-type surfaces} that had been  formulated circa 2010
      by the second and third authors of  this Note, see \cite{KL26}. 
      
    \item\label{item:intro.b} In~\cite{DLL26}, jointly with Willie Rush Lim, the (MLC-type) rigidity was established for the renormalization-attractor of neutral quadratic polynomials. Moreover, a strategy was presented to promote this rigidity to uniform hyperbolicity of neutral renormalization. The authors believe that, 
    using the  molecule \emph{a priori} bounds, this could be further promoted to uniform hyperbolicity of the molecule renormalization, 
    yielding the {\em area-zero property} of the boundary of the Molecule.
    \item In~\cite{DLL25}, jointly with Yusheng Luo, pseudo-Siegel bounds were extended to the setting $\psi^\bullet$-ql maps of neutral type, incorporating new features; see~\S\ref{sss:Equid.tm}. In~\cite{DLy26c}, the appropriate bounds were established for the $\varepsilon$-truncated part $\Mol^\varepsilon$ of the main Molecule; see~\S\ref{ss:Mol.renorm}. This result was announced at 
     the ICM-26 by the first author \cite{DudICM}. 
\end{enumerate}

This brings us to the final steps: the \emph{Interpolation} between the (definitely) positive and zero entropy settings of the Near-Degenerate Regime. A key issue is that the postcritical set can blow up in the limit as a parameter approaches the main Molecule. To deal with this phenomenon, 
the authors of this Note designed the \emph{Virtual Renormalization} by considering only \emph{partial} postcritical sets \cite{DKL25}. This paper treats near-molecule combinatorics that are $\varepsilon$-away from the main cardioid (neutral dynamics).

The final step, \emph{a priori} bounds for \emph{virtually neutral renormalization}, is 
currently being treated 
% in preparation
in a joint paper with  Alex Kapiamba and Willie Rush Lim \cite{DKKLL}
(see \S \ref{s:virtual}).

With the above {\em a priori} bounds in hands,
it is fairly straightforward to prove rigidity
 and hence MLC: see \S \ref{rigidity sec}.

 In conclusion, we would like to make the following remarks: 
 \begin{enumerate}[label=\text{(\arabic*)},font=\normalfont,leftmargin=*]
     \item\label{item:intro.1} Dynamical Renormalization was discovered 50 years ago by Feigenbaum and, independently, by Tresser and Coullet. Through numerical experiments, they discovered a \emph{universality law} governing a seemingly chaotic transition from zero to positive entropy as illustrated in Figure~\ref{Fig:Feigenb.par}. This is intimately related to the renormalization phenomenon in the Quantum Field Theory and Statistical Mechanics. 
     \item The Renormalization Theory in Dynamics has always been guided by a deep insight (initially from Physics) into what the structure should be. The Local Connectivity of the Mandelbrot set is one of the most well-known manifestation of the
      underlying renormalization structure.
     \item The 2025-status of MLC and renormalization theory was summarized by the first author in~\cite{DudICM}, published in the ICM-26 Proceedings. The current Note completes  
     \cite[\S4]{DudICM}. We single out here   %focus here on 
     the final subtleties of the Near-Degenerate regime and  indicate %explain 
     how to resolve them. 

      \item The approach to MLC summarized in this Note is through a comprehensive understanding of \emph{all} dynamical scales for \emph{all} parameters of the Mandelbrot set. With appropriate understanding, cf. \cite{DudICM}, all first return maps of all quadratic polynomials (and beyond) should belong to a well-controlled class of maps. 
     \item In his ICM-14 plenary address~\cite{Lyu14}, the third author suggested 
     that the 2D H\'enon family could be a natural challenge for the \RN{21}th century Dynamics. 
     The Density of Hyperbolicity \emph{fails} in the H\'enon family due to the \emph{Newhouse Phenomenon}. However, by employing the {\em probabilistic viewpoint} 
      (cf. with
      Palis Conjectures and Regular vs Stochastic Dichotomy for real unimodal maps,
    see \cite{LyuNotices}), 
      one may still hope for  a probabilistic MLC-level control there. 
      \\ A longstanding motivation for exploring  the 1D quadratic family has been the search for  fundamental structures that would also give an insight into the Newhouse 
      and more complicated  phenomena in higher dimensions.
 \end{enumerate}

\bigskip
{\bf Remark.} Initially we intended to make the announcement of our results 
in the beginning of  the upcoming program on Renormalization and MLC at the SCGP
(on January 5, 2027).  Just before this event (on Decemeber 21), a proof of MLC was announced to be found by LLMs. While working on our program, AI has not been used in any capacity.
We are grateful to Alex Kapiamba and Willie Rush Lim for their review and feedback on this Note.

\section{7 steps in the Near-Degenerate Program}\label{s:7.steps}
In this section we will give a general outline of the path to MLC.
% The purpose of this Note is to summarize where we stand and to design the final seventh step towards MLC.  
The \emph{Seven Steps} refer to \emph{a priori} bounds for quadratic polynomials
in seven renormalization regimes. Here \emph{a priori} bounds mean 
uniform bounds on dynamical conformal moduli that yield 
precompactness of renormalizations %first return maps 
in all relevant scales. 
All seven steps are carried in the Near-Degenerate Regime.

The Near-Degenerate Regime is a machinery
(a collection of ideas and techniques) to establish \emph{a priori} bounds. 
Since it operates at a basic topological level, arguments developed for different 
renormalization  schemes in various dynamical scales turn out to be 
\emph{compatible} provided the renormalization setting is  carefully %appropriately 
prepared. 
We recognize the following \emph{seven steps} that cover \emph{all combinatorial patterns} arising for quadratic first return maps:

\msk
\textcolor{red}{$\bullet$ Positive Core-Entropy Setting:}
\begin{itemize}
    \item[{\setword{\textcolor{red}{[pQL]}}{Case:pQL}}] Bounded-type {Primitive QL} Case
     \cite{K06} with an input from \cite{KL09a}, see~\S\ref{ss:Step1};
    \item[{\setword{\textcolor{red}{[Puz]}}{Case:Puz}}]  {Puzzle} Case \cite{KL08, KL09b}, see~\S\ref{ss:Step2}.
\end{itemize}

\msk
\textcolor{blue}{$\bullet$ Zero Core-Entropy Setting:}
\begin{itemize}
    \item[{\setword{\textcolor{blue}{[Neut]}}{Case:Neut}}]  {Neutral} Case \cite{DLy22}, see~\S\ref{ss:MLC:neut};
    \item[{\setword{\textcolor{blue}{[sQL]}}{Case:sQL}}] Bounded-type Satellite QL Case\cite{DLy26b}, see~\S\ref{ss:QL.sat};
    \item[\setword{\textcolor{blue}{[$\Mol^\varepsilon$]}}{Case:Mol}] the anti-cauliflower Molecule Case \cite{DLy26c}, see~\S\ref{ss:Mol.renorm}.
\end{itemize}

\msk
\textcolor{violet}{$\bullet$ Interpolation Setting:}
\begin{itemize}   
    \item[{\setword{\textcolor{violet}{[vQL]}}{Case:vQL}}] Near-Bounded-Satellite  Virtual Primitive QL Case 
          \cite{DKL25}, see~\S\ref{ss:Step6};
     \item[{\setword{\textcolor{violet}{[vNeut]}}{Case:vNeut}}]  {Near-Neutral Virtual Primitive QL Case,}  in progress,
            see \S\ref{ss:Step7},.
\end{itemize}

\msk
The above classification is \emph{complete}, can be derived from elementary renormalization postulates~\cite{DudICM}, and reflects the historical development of the theory.

\section{Positive core-Entropy setting}\label{positive entropy sec}

On the dynamical scales with definite \textcolor{red}{positive core-entropy} $\varepsilon\ge 0$, the theory was fully developed in the 2000s. It covers all combinatorics satisfying the anti-Molecule condition; these are the scales representing~\ref{Case:pQL} and~\ref{Case:Puz} cases of~\S\ref{s:7.steps}. At that time, the theory 
reenvisioned the foundational \emph{a priori} bounds phase of the QL Renormalization Theory.

As Figure~\ref{Fig:NDG:PositiveEntropy} illustrates, the \textcolor{red}{positivity of entropy} prevents dynamically invariant horizontal degeneration. Consequently, the vertical degeneration dominates in the Thin-Thick Decomposition; see Figure~\ref{Fig:NDG:TTD}. Below we will summarize how this source of control leads to desired \emph{a priori} bounds. 

We emphasize in~\S\ref{ss:rem.bnds.surfaces} a key subtlety: Riemann surfaces usually should be of high but bounded type. An alternative approach with unbounded-type surfaces is outlined in~\S\ref{ss:ndr.unbounded}.

\subsection{QL renormalization} We write quadratic polynomials  in the standard form 
\begin{equation}
\pol_c\colon z\mapsto z^2+c.
\end{equation}
The \emph{Mandelbrot set} $\MM$ is the set of parameters $c$ so that the \emph{filled Julia set} $\filled_{\pol_c}$ of $\pol_c$ is connected. The $\filled_{\pol_c}$ is also known as the \emph{non-escaping set} (to infinity).

Yoccoz' results from the early 1990s reduced MLC Conjecture to the following rigidity statement~\cite{Hub93}:
\begin{multline}\label{eq:Yocc.results}
    \qquad \text{ if } \quad \MM_{1}\supsetneq\MM_2 \supsetneq \dots \supsetneq\MM_n \supsetneq\dots  \qquad\text{ are nested small copies of $\MM$,} \\ \text{then } \quad \bigcap_{n=1}^{\infty} \MM_n=\{c\}\quad\text{ is a singleton. }\qquad\end{multline}
This linked MLC to the Renormalization Theory.

\subsubsection{Quadratic-like Renormalization}
 If the parameter $c$ is in a small copy $\MM_1\subsetneq \MM$ of the Mandelbrot set (and $c$ is not the cusp of $\MM_1$), then there is an associated quadratic-like (``ql'') map  
 \begin{equation}
 \label{eq:dfn.f_1}  f_1=\pol_c^{p_1}\colon U_1 \ \overset{2:1}\longrightarrow\ V_1,\qquad U_1\subset V_1    
 \end{equation}   
  realizing the first return of points in $U_1$ back to $V_1$. The combinatorics of the first return is encoded in $\MM_1$. Here $p_1$ is the \emph{period} of $\MM_1$ and $V\supset U$ are Jordan domains around a small filled Julia set $\filled_{f_1}$ of $f_1$.

 We refer to $\pol_c\leadsto f_1$ as a \emph{ql renormalization} of $\pol_c$. Similarly, if $c\in \MM_2\subsetneq \MM_1$, then there is an associated secondary ql renormalization $f_1\leadsto f_2$. And so on.

\begin{figure}[t]  \centering
   \includegraphics[width=14cm,trim={0 15 0 10},clip]{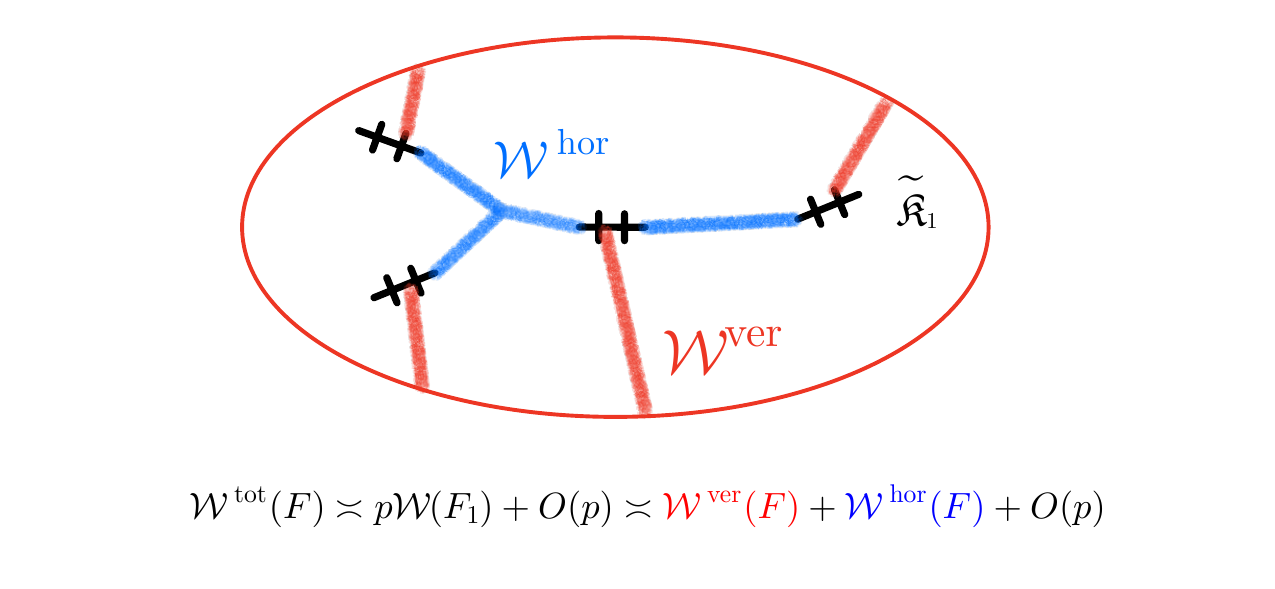}
   \caption{Given the dynamical plane of $F$ (cf, Figure~\ref{fig:Inflation}), we can apply the Thin-Thick Decomposition~\S\ref{sss:TTD} relative to the cycle $\widetilde\filled_1$ of small filled Julia sets. The total degeneration $\Width^\tot(F)$ is essentially $p\Width(F_1)$ and its has two components: the horizontal $\Width^\text{hor}(F)$ and vertical $\Width^\text{ver}(F)$. It is a consequence of~\eqref{eq:DD.A} that the error term is``$O(p)$''.}
   \label{Fig:NDG:TTD}
\end{figure}

\subsubsection{Width and moduli of ql maps} Given a ql map $f \colon U \ \overset{2:1}\longrightarrow\ V$ with a non-escaping set $\filled_f$, the \emph{modulus} of $f$ is either 
\begin{equation}
\label{eq:bmod_f}
\mod (f)\coloneqq \mod( V\setminus U)\qquad \quad\text{ or }\quad\qquad \bmod(f)\coloneqq \mod (V\setminus \filled_f).
\end{equation}
If $\filled_f$ is a Cantor set, then $\bmod(f)$ is the supremum of moduli over all annuli in the correct homotopy class separating $\partial V$ from $\filled_f$. Both quantities in~\eqref{eq:bmod_f} control the compactness of ql maps. 

We will be considering the dual quantity of $\bmod(f)$, called the \emph{width} or the \emph{degeneration} of $f$:
\begin{equation}  
     \Width(f) \coloneqq \frac{1}{\bmod(f)} .
\end{equation}

\subsubsection{A priori bounds} A foundation of any renormalization theory is a priori bounds: as we zoom into the Julia set and endow it with the first return map, we expect precompactness. \emph{A priori} bounds imply that the first return maps form a precompact class of maps. With appropriate understanding, first return maps maps of all quadratic polynomials should be uniformly precompact: roughly  (see~~\cite{DudICM} for details), either the expansion dominates (the renorm-expanding case), or there are well-defined geometric limits (the renorm-balanced case).  

 In this Note, we will be focusing on \emph{ql a priori} bounds (\S\ref{sss:ql.bounds}) and pseudo-Siegel bounds (\S\ref{ss:MLC:neut}).

\subsubsection{Quadratic-like a priori bounds}\label{sss:ql.bounds} Assume a parameter $c$ belong to a nested intersection of small Mandelbrot sets (cf. \eqref{eq:Yocc.results}):
\begin{equation}
\label{eq:MM_n.inters}
    c \in  \bigcap_{n\ge 1} \MM_n, \qquad \MM\equiv \MM_0 \supsetneq \MM_1 \supsetneq \MM_2 \supsetneq \dots  \supsetneq \MM_n\supsetneq\dots
\end{equation}
We say that the associated ql renormalizations $f_n$ of $\pol_c$ admit \emph{ql a priori} bounds if there is a $K>0$ such that for all $f_n$ we have
\begin{equation}
\label{eq:bounds.f_n}
\Width(f_n)\le K, \qquad \qquad  \text{so that }\qquad \bmod(f_n)\ge \varepsilon \coloneqq \frac{1}{K}
\end{equation}
with respect to appropriate choices of ql domains $f_n \colon U_n \ \overset{2:1}\longrightarrow\ V_n$.

Condition~\ref{eq:bounds.f_n} implies that all maps $f_n$ belong to a precompact class. This condition follows from a more canonical Condition~\eqref{eq:bounds.F_n}.

\subsubsection{Inflation: canonical $\psi$-ql renormalization}\label{sss:psi.ql} A canonical form of~\eqref{eq:dfn.f_1}, called \emph{a $\psi$-ql renormalization}
\begin{equation}
 \label{eq:dfn.F_n}
    \big[F_1= (f_1,\iota_1)\colon \bU_1\rightrightarrows \bV_1\big]\ \supset \ \big[(f_1, \hookrightarrow) \colon U_1 \ \rightrightarrows  V_1\big]
\end{equation}
is obtained by \emph{inflating} $f_1 \colon U_1\ \overset{2:1}\longrightarrow\ V_1$. 
(This was first introduced in \cite{K06} as \emph{localization};
the notion of inflation was developed in \cite{DKL25}, 
generalizing both localization and the pseudo-puzzle construction of \cite{KL08}.)
As a result, the map 
$F_1\colon \bU_1  \ \overset{2:1}\longrightarrow\  \bV_1$ is a branched covering extending $f_1 \colon U_1 \ \overset{2:1}\longrightarrow\ V_1$, while $\iota_1$ is an immersion extending the inclusion $U_1 \hookrightarrow V_1$. The \emph{width} of $F_1$ is 
\[\Width(F_1)=\Width(\bV\setminus \filled_{F_1}),\]
where $\filled_{F_1}$ is the filled Julia set of $F_1$. 

A $\psi$-ql renormalization can be iterated $F_1\mapsto F_2\mapsto\dots $. The width of these renormalizations controls the precompactness: if
\begin{equation}
\label{eq:bounds.F_n}
\Width(F_n)\le K
\end{equation}
for a given $K$, then each $F_n$ admits a ql restriction so that~\eqref{eq:bounds.f_n} holds (with a different $K$).
\begin{figure}[t]
    \centering
    \includegraphics[width=1\linewidth]{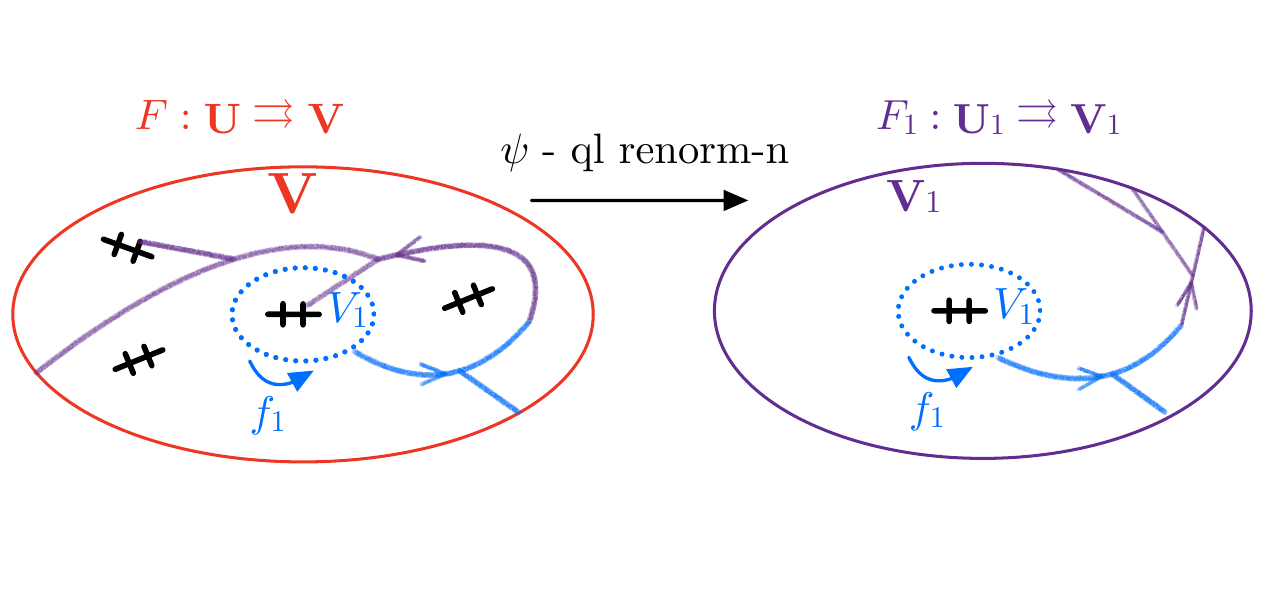}
    \caption{Illustration to a $\psi$-ql renormalization; see~\S\ref{sss:psi.ql}. The dynamical system $F_1$ is obtained from $f_1$ by extending the latter along all paths (shown in the pencil style) in $\mathbf V\setminus \filled_1$, where $\widetilde \filled_1$ (in black) is the $F$-orbit of the filled Julia set of $f_1$.}
    \label{fig:Inflation}
\end{figure}

The inflation is illustrated in Figure~\ref{fig:Inflation}. Given $F\equiv F_0$ as in~\eqref{eq:dfn.F_n}, the $F_1$ arises by extending $f_1\colon U_1\setminus V_1$ along all paths in $\mathbf V\setminus \widetilde \filled_1$, where $\widetilde \filled_1$ is the periodic cycle of small filled Julia sets of $f_1$. See~\cite{K06} for more details.

\subsection{Bounded-type primitive ql levels}
\label{ss:Step1}

Assume that $F_1$ is a primitive ql renormalization of $F$ with a period $p$ as in Figure~\ref{fig:Inflation}. 

\subsubsection{Thin-Thick Decomposition}\label{sss:TTD} Let us analyze how the degeneration of $F_1$ is developed in the dynamical plane of $F$. Since $F$ has $p$ small (filled) Julia sets of $F_1$, the total degeneration around these small Julia sets is $\Width^\tot\asymp p \Width(F_1)-O_p(1)$, where an additive error $O_p(1)$, that depends on $p$, comes from a variant of the Thin-Thick Decomposition; see Figure~\ref{Fig:NDG:TTD}. We can decompose $\Width^\tot=\Width^\ver+\Width^\hor$, where
\begin{itemize}
    \item  $\Width^\hor$ is the \emph{horizontal} degeneration between any pair of two small Julia sets; and
    \item  $\Width^\ver$ is the \emph{vertical} degeneration between $\partial \bV$ and any small Julia set.
\end{itemize}

\begin{figure}[t]  \centering
   \includegraphics[width=14cm,trim={0 15 0 10},clip]{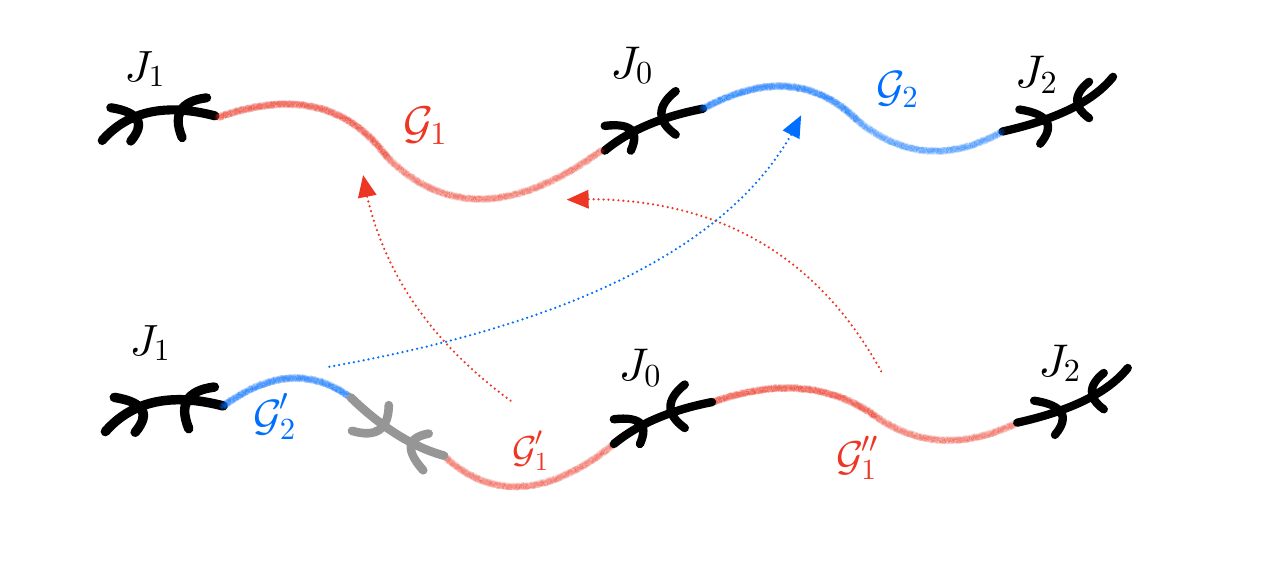}
   \caption{Illustration to the positive entropy argument, \S\ref{ss:Step1}, the airplane combinatorics.}
   \label{Fig:NDG:PositiveEntropy}
\end{figure} 

\subsubsection{Positivity of Entropy} A key claim in~\cite{K06} is that $\Width^\ver\succeq \Width^\tot-O_p(1)$; i.e., the vertical part has a definite proportion. Since small Julia sets of $F_1$ are within the bigger Julia set of $F$, the claim implies
\begin{equation}
    \label{eq:key:PosEnropy} \Width(F)\ge \Width^\ver \ \succeq\  p\Width(F_1) -O_p(1).
\end{equation}

The idea behind $\Width^\ver\succeq \Width^\hor$ is illustrated in Figure~\ref{Fig:NDG:PositiveEntropy}. Assume by contradiction that  $\Width^\hor\gg \Width^\ver$, i.e., $\Width^\ver$ is negligible. It is a meta-principle that a degeneration should be invariant under dynamics. A simple pullback argument then implies that the degeneration $\Width^\hor$ is (eventually) aligned with the Hubbard tree of $f$ and is represented by two \emph{wide rectangles} $\mathcal G_1$ and $\mathcal G_2$ depicted on the figure as narrow (for convenience) red and blue rectangles in the pencil style. Since $\Width^\ver$ is negligible, 
 \begin{itemize}
     \item (most of) $\mathcal G_2$ overflows a lift $\mathcal G''_1$ of $\mathcal G_1$; and 
     \item (most of) $\mathcal G_1$ overflows a lift $\mathcal G'_2$ of $\mathcal G_2$ and then a lift of  $\mathcal G'_1$ of $\mathcal G_1$.
 \end{itemize}
This is impossible by the  Gr\"otzsch inequality and~\eqref{eq:key:PosEnropy} follows.

\subsubsection{Amplification at shallower levels} By applying~\eqref{eq:key:PosEnropy} to $F$ and its $n$th renormalization $F_n$ with a big period $p_n\gg 1$; we obtain
\begin{equation}
    \label{eq:key:PosEnropy:f_n} \Width(F)\ \succeq \ p_n\Width(F_n) -O_{p_n}(1)\ \gg\  \Width(F_n)\qquad\qquad \text{if }\quad \Width(F_n)\gg_{p_n}\ 1.
\end{equation}
This implies \emph{a priori} bounds in the primitive bounded-type ql case: the degeneration $\Width(f_m)$ can not become big because, otherwise, the degeneration of $\Width(f_{m-n})$ will be even bigger. 

Estimate~\eqref{eq:key:PosEnropy:f_n} incorporates the following informal principle of the nearDegenerate Regime popularized by the second author in the 2000s:
$$
\text{\em If life is bad now, it was even worse some time earlier.}
$$
Or in math terms:
$$
\text{\em  If there is big degeneration on some renormalization level, }
$$
$$
\text{\em  then there is even a bigger one on a more shallow level.}
$$

\begin{figure}[t]  \centering
   \includegraphics[width=14cm,trim={0 0 0 0}, clip]{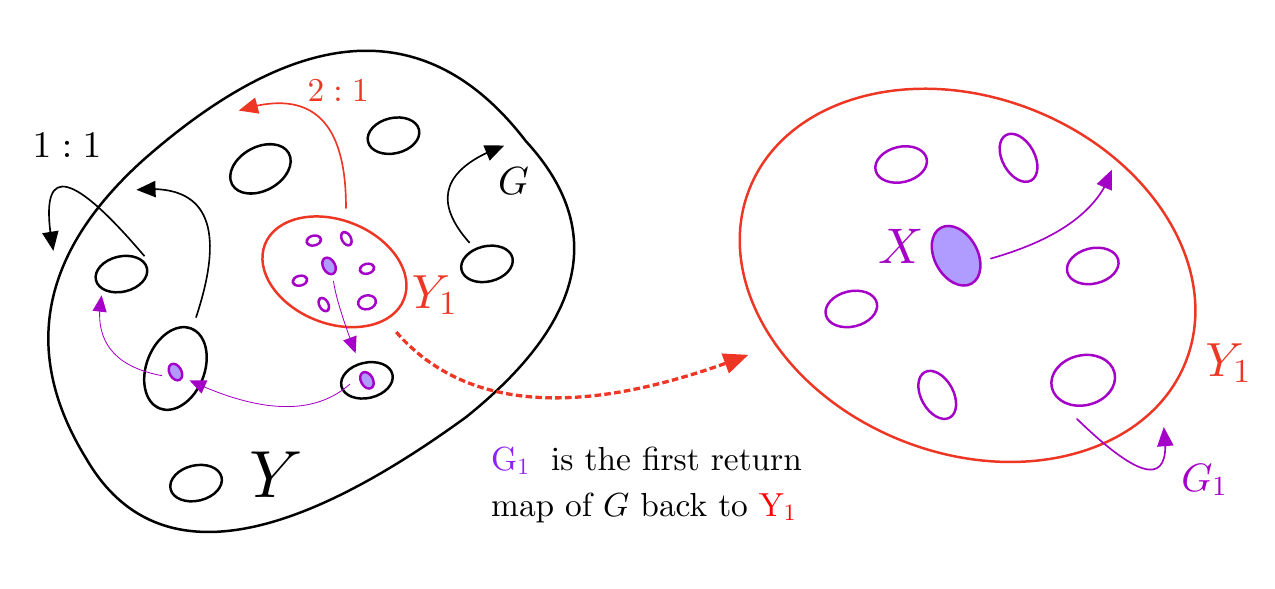}
   \caption{Puzzle (or generalized ql) Renormalization $G_1$ is the first return of $G$ to a puzzle $Y_1$, see~\S\ref{ss:Step2}. Note that the appropriate form of the Inflation ($\psi$-puzzles) needs to be applied.}
   \label{Fig:QL_renorm}
\end{figure}

\subsection{A key remark: a high but bounded-type surface}\label{ss:rem.bnds.surfaces} We emphasize the following subtlety in~\eqref{eq:key:PosEnropy}: the period of $p_n$ is assumed to be big but \emph{still bounded} as the additive error $O_{p_n}(1)$ depending on $p_n$ needs to be bounded. This is the boundedness assumption on the Riemann surface, and it allows one to routinely remove buffers in wide families arising from the Thin-Thick Decomposition.

The boundedness assumption is respected in all 7 Cases stated in~\S\ref{s:7.steps}.

An alternative approach focusing on unbounded-type surfaces has been explored in~\cite{KKL26}; see~\S\ref{ss:ndr.unbounded}. 

\subsection{Puzzle levels: along Principal Nests}
\label{ss:Step2}

Assume now that the period $p$ of $F_1$ rel $F\equiv F_0$ is big. We assume here that $F_1$ is the first ql renormalization of $F$ of the primitive type; this renormalization is encoded by a maximal primitive copy $\MM_1$ of $\MM$. The renormalization $F\mapsto F_1$ can be factorized using the puzzle renormalization, see Figure~\ref{Fig:QL_renorm}, 
\begin{equation}
\label{eq:PuzRenorm}
  F\mapsto G_1\mapsto G_2\mapsto \dots \mapsto G_k \mapsto F_1.
\end{equation}
This is known as the (modified) \emph{Principal Nest}~\cite{Lyu97}. Note that the appropriate form of the Inflation (cf. \S\ref{sss:psi.ql}), called \emph{$\psi$-puzzles}~\cite{KL08}, needs to be applied. The $\psi$-puzzles motivate $\psi_{\min}$-ql renormalization illustrated in Figure~\ref{fig:psi_min_max}

If the copy $\MM_1$ is $\varepsilon$-away from the main molecule (the \emph{anti-Molecule} property) and $p\gg_\varepsilon \ 1$, then the Principal Nest of~\eqref{eq:PuzRenorm} is combinatorially substantial and provides amplification of the degeneration. Roughly, the argument goes as follows. Using the notations of Figure~\ref{Fig:QL_renorm}, as $X$ travels around $Y$, the~\cite[Covering Lemma]{KL09a} efficiently spreads the degeneration around. Then the~\cite[Quasi-Additivity Law]{KL09a} collects the degeneration along the orbit of $X$; this eventually leads to:
\begin{equation}
    \label{eq:f:f_1:PrincNest} \Width(f) \gg \Width (f_1)\qquad\qquad \text{ if }\quad \Width(f)\gg_\varepsilon\ 1\quad \text{ and }\quad  p\gg_\varepsilon 1.
\end{equation}
Together,~\eqref{eq:key:PosEnropy:f_n} and~\eqref{eq:f:f_1:PrincNest} imply the \emph{a priori} bounds and MLC under the anti-molecule condition~\cite{KL08, KL09b}.

\subsubsection{First Dynamical Scale $G_1$ of Principal Nest}\label{sss:PN:G_1} The principal nest~\eqref{eq:PuzRenorm} provides a satisfactory control of all scales \emph{between} $G_1$ and $F_1$. The anti-Molecule property can be reformulated as 
\begin{equation}
\label{eq:scale:anti.molec}
    \text{Dynamical Scale of $F$ } \ \asymp \ \text{ Dynamical Scale of $G_1$}.
\end{equation}

If~\eqref{eq:scale:anti.molec} is violated, then the dynamical scales between $F$ and $G_1$ are \emph{near-Molecule} and are encoded in the Initial Bifurcation Sequence; see~\S\ref{ss:IBS}. The geometric control of these scales is a primary motivation for the Virtual Renormalization, \S\ref{s:virtual}

\newcommand{\wcan}{\mathcal{W}_{\text{can}}}
\newcommand{\fcan}{\mathcal{F}_{\text{can}}}

\subsection{Unbounded-type Near-Degenerate regime}\label{ss:ndr.unbounded}
Given any compact bordered Riemann surface $S$,
we can realize the thick-thin decomposition of $S$ as an embedded \emph{canonical foliation} $\fcan^S$\cite{K06},
and then define the arc-diagram $\wcan^S$,
where $\wcan^S(\alpha)$ is the width of the paths in $\fcan^S$ that represent $\alpha$. 
For each boundary component $A$ of $S$, 
we let $\gamma_A$ be the geodesic around $A$,
and we let $\WW(A)$ be the width (reciprocal modulus) of the annular cover of $S$ associated to $\gamma_A$.
We then define the \emph{defect} at $A$ by
  \[ \DD(A) := \WW(A) - \left< \wcan^S, \gamma_A \right>. 
\]
It is then clear that $\DD(A)$ is non-negative;
in \cite{KKL26} (following \cite{KL26}) we prove that 
\begin{equation}\label{eq:DD.A}
\sum_{A} \DD(A) = O(|\chi(S)|),
\end{equation}
so the average defect is universally bounded. 
Using this we can show, 
for \emph{any} primitively renormalizable $f$,
that either most of the arcs (by weight) of $\wcan^S$ loop around a bounded number of small Julia sets,
or there is a one-sided localized \emph{wave} with width much larger than the standard width at a small Julia set.

In \cite{KKL26} we then consider \emph{parabolically bounded} renormalization,
which is bounded renormalization with an arbitrary number of ``cloned'' limbs inserted into a \emph{translation region} around the $\alpha$ fixed point,
so that the rotation number of $\alpha$ is $1/q$, and the dynamics acts just by translation (rotation by $1/q$) in the translation region, without any new small Julia sets appearing. 
In this setting we can then address each of these two cases in turn.
In the former (tame) case of the previous paragraph, 
the canonical weighted-arc diagram is nearly invariant in the translation region,
and a version of the entropy argument applies to obtain a contradiction to the assumption that the total vertical weight is a small fraction of the total horizontal.
In the latter (wave) case,
it suffices to break the wave so that a definite proportion of its width spills into vertical weight. 
The Wave Lemma of \cite{DLy26b} describes the basic idea in the bounded case: the wave can be pushed forward and loses weight only when it becomes vertical; it can not be pushed forward indefinitely because it grows in combinatorial length. 
This is then extended to the parabolically bounded case with a \emph{fast-forward} through the translation region with uniform estimates independent of the number of limbs at $\alpha$. 
This notion of fast-forward is then used in the Virtual Neutral Case of~\S\ref{ss:Step7}.

\begin{figure}[t]  \centering
   \includegraphics[width=14cm,trim={0 15 0 10},clip]{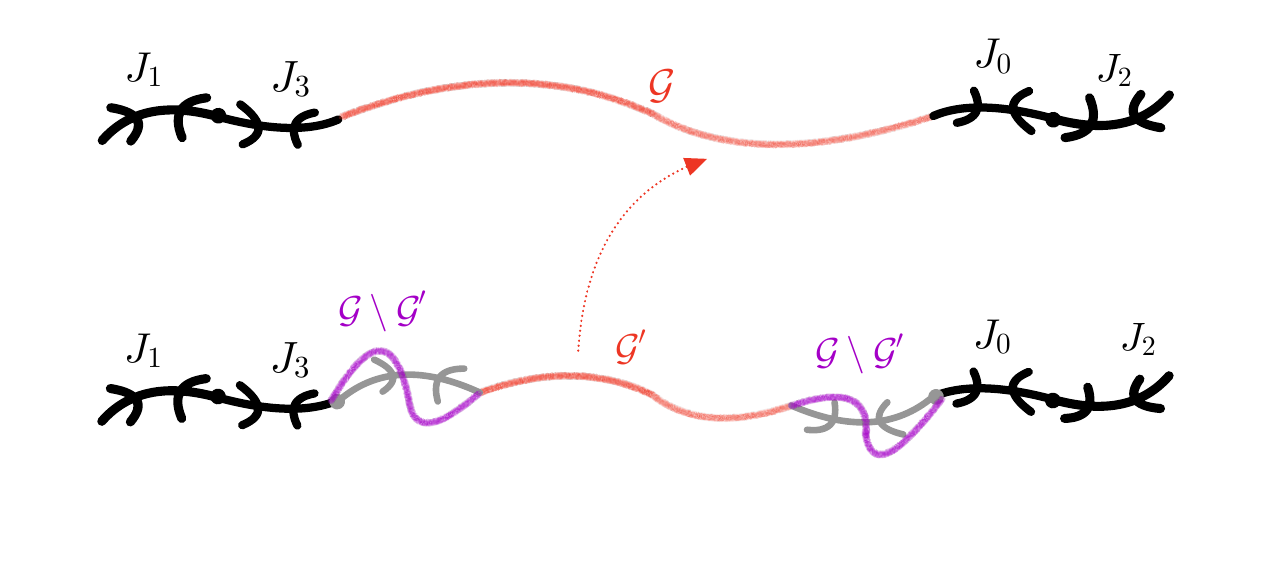}
   \caption{Illustration to~\S\ref{ss:QL.sat}: if $\mathcal G$ is invariant rel $\delta$, then $\Width(\mathcal G\setminus \mathcal G')\ge C_\delta\Width(\mathcal G)\gg \Width(\mathcal G)$.}
   \label{Fig:NDR:ZeroEntropy}
\end{figure} 

\section{Zero core-Entropy setting}\label{s:zero.entropy}

\begin{figure}[t]  \centering
   \includegraphics[width=16cm,trim={0 5 0 5},clip]{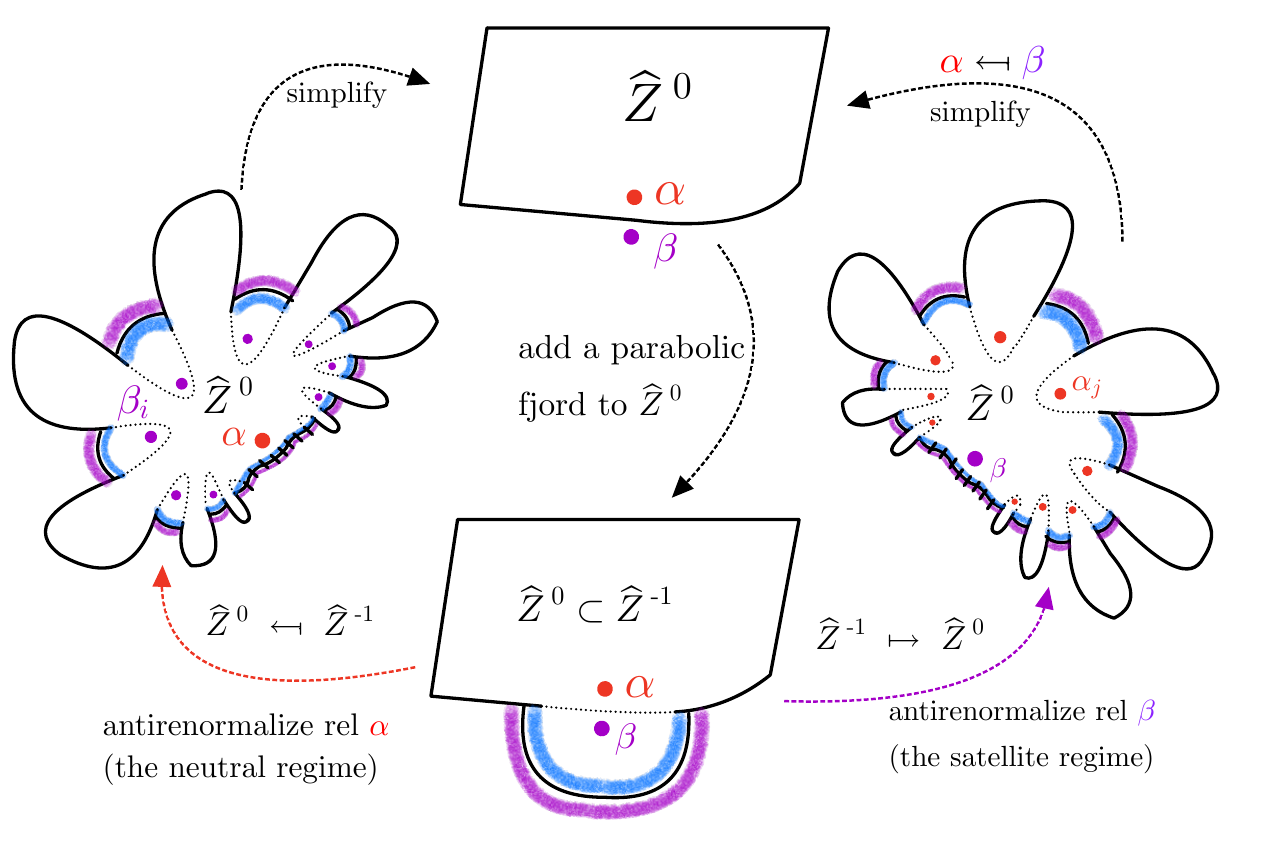}
   \caption{Left loop: the interaction between pseudo-Siegel disks and neutral sector antirenormalization, see~\S\ref{sss:wZ.dfn}. Right loop: the satellite case; see Figure~\ref{fig:virt.Neutral} for more details about the regularization meachanism.} 
   \label{Fig:NearDegRegimIllustr}
\end{figure}

The Near-Degenerate Regime in the \textcolor{blue}{zero core-entropy} setting emerged in~\cite{DLy22} (announced in November 2019) from an attempt to unify two neutral renormalization theories, near-Parabolic and Siegel. On near-neutral dynamical scales, various horizontal-type invariant degenerations can actually exist due to the \emph{Non-JLC phenomenon}: there are non-locally connected Julia sets on the main molecule $\Mol$ of the Mandelbrot set. The non-JLC mechanism is illustrated in Figure~\ref{Fig:NearDegRegimIllustr} and can be efficiently controlled by \emph{pseudo-Siegel disks} that are constructed to consume most of the invariant degeneration. Consequently, ~\cite{DLy22} establishes \emph{pseudo-Siegel bounds} yielding a desired precompactness of neutral renormalization; see~\S\ref{sss:wZ.dfn} for more details.

A desired control at the bounded-type satellite ql parameters was established in~\cite{DLy26b} (announced in 2021); see~\S\ref{ss:QL.sat} for details. In particular, it confirmed MLC at the classical Feigenbaum parameter illustrated in Figure~\ref{Fig:Feigenb.par}. A source of control is illustrated in Figure~\ref{Fig:NDR:ZeroEntropy}; this argument was motivated by pseudo-Siegel bounds (see~\cite[Remark 1.8]{DLy22}). 

In~\cite{DLL25}, jointly with Yusheng Luo, pseudo-Siegel bounds were extended to the setting $\psi^\bullet$-ql maps of neutral type. A key new feature is the Equidistribution Theorem summarized in~\S\ref{sss:Equid.tm}. The $\psi^\bullet$-ql version was used in~\cite{DLu25} to establish certain uniform \emph{a priori} bounds for hyperbolic components of disjoint type in the space of rational maps.

Jointly, the Neutral and Satellite ql renormalizations naturally form the \emph{Molecule Renormalization}; see~\cite[Appendix C]{DLS}. The main molecule $\Mol$ of the Mandelbrot set consists of parameters that are infinitely renormalizable under this unified renormalization. Just like puzzle renormalization slows down primitive ql, the (fast) Molecule Renormalization slows down the satellite ql.

The Near-Degenerate regime for the Molecule Renormalization was designed in \cite{DLy26c} (announced in Fall 2025 and then at the ICM 2026); see~\S\ref{sss:Equid.tm} for a summary. This provides the desired bounds for the $\varepsilon$-truncated Molecule $\Mol^\varepsilon$. As explained in~\S\ref{ss:Step7}, the full Satellite Case of MLC follows from further development of the virtual near-neutral setting.

\subsection{Bounded-type Satellite ql levels} \label{ss:QL.sat} On satellite ql levels, degeneration along non-invariant rectangles is amplified at shallower levels (as in~\S\ref{ss:Step1}), while degeneration along combinatorially invariant rectangles is amplified at deeper levels.

Instead of filled Julia sets as in~\S\ref{ss:Step1}, we consider \emph{bushes}; they are bouquets of filled Julia sets  of the next level.

Assume now that $F_1$ is a satellite ql renormalization of $F$ of bounded-type. The key difference with the primitive case~(\S\ref{ss:Step1}) is the existence of combinatorially invariant rectangles $\mathcal G$ between small Julia sets as illustrated in Figure~\ref{Fig:NDR:ZeroEntropy}. Below, we sketch how to continue the argument behind~\eqref{eq:key:PosEnropy:f_n} in the presence of such a $\mathcal G$.

Let us assume that most of the $\Width^\tot$ is within $\mathcal G$. For a small $\delta>0$, the $(1-\delta)$ part of $\mathcal G$ overflows its lift $\mathcal G'$ as shown in the figure. However, before entering the rectangle $\mathcal G'$, curves forming the above $(1-\delta)$-part of $G$ must travel through preperiodic Julia sets as depicted using purple color. Let us denote by $\mathcal G\setminus \mathcal G'$ the family of such purple subcurves. Since $\mathcal G, \mathcal G'$ have almost the same width, up to ``$(1-\delta)$'', the Gr\"otzsch inequality implies
\begin{equation}
    \label{eq:NDR:SatCase} \Width(\mathcal G\setminus \mathcal G') \ge C_\delta\  \Width(\mathcal G), \qquad\qquad \text{where $\ C_\delta\to \infty\ $ as $\ \delta\to 0$}.
\end{equation}

The~\cite[Wave Lemma]{DLy26b} allows us to interpret the quantity $\Width(\mathcal G\setminus \mathcal G')$ as the degeneration  $\Width(F_{2})$ on a deeper level. Considering now $F, F_n$ and $F_{n+1}$, Estimate~\eqref{eq:NDR:SatCase} gives us the following refinement of 
\eqref{eq:key:PosEnropy:f_n}:  either 
\begin{enumerate}[label=\text{(\roman*)},font=\normalfont,leftmargin=*]
    \item\label{item:NDR:sat:1} $ \Width(f)\ \succeq_\delta \ p_n\Width(F_n) -O_{p_n}(1)$; or
    \item\label{item:NDR:sat:2} $\Width(F_{n+1})\ge C_\delta\ \Width(F_n)$.
\end{enumerate}

The Alternative~\ref{item:NDR:sat:2} is prevented by the Teichm\"uller contraction. Indeed, given a bound $\overline p$ on the relative period $p_{m+1}/p_m$ of $F_{m+1}$ rel $F_m$, the degeneration of $\Width(F_m)$ can grow at most exponentially fast:
$\Width(F_m)=O(\Delta^m_{\overline p})$. Therefore, by selecting $\delta>0$ to be sufficiently small so that $C_\delta\gg \Delta_{\overline p}$ is sufficiently big, alternative~\ref{item:NDR:sat:2} is eventually prevented on some levels. We also select $n$ sufficiently big so that $p_n$ dominates the multiplicative constant representing ``$\succeq_\delta$''.  Alternative~\ref{item:NDR:sat:1} implies \[ \Width(F)\ \succeq_\delta \ p_n\Width(F_n) -O_{p_n}(1)\ \gg\  \Width(F_n)\qquad \qquad \text{ if }\  \Width(F_n)\gg_{p_n} \ 1.\]

\begin{thm}[\cite{DLy26b}]
\label{thm:MLC:Feigenb} A priori bounds and MLC hold for all ql-combinatorics of bounded type. 
\end{thm}
\noindent In particular, MLC holds at the period-doubling Feigenbaum parameter illustrated in Figure~\ref{Fig:Feigenb.par}. Theorem~\ref{thm:MLC:Feigenb} has also universality implications as illustrated in Figure~\ref{Fig:Feigenb.par}; see~\cite{LyuFeigen} for details.

The arguments of~\S\ref{ss:Step2} can also be integrated with those in Theorem~\ref{thm:MLC:Feigenb}; the combination, see~\cite{DKL22}, yields MLC along the real line and along any vein of the Mandelbrot set.

\subsection{Neutral Levels: \emph{pseudo-Siegel} bounds}\label{ss:MLC:neut} In this subsection, we detail the following statement:
\begin{thm}[\cite{DLy22}]
\label{thm:wZ}
Uniform pseudo-Siegel a priori bounds hold for all neutral quadratic polynomials.
\end{thm}
\noindent Moreover, Theorem~\ref{thm:wZ} has an extension to the setting of quadratic-like maps; see~\S\ref{sss:Equid.tm}.

\subsubsection{Psuedo-Siegel disks}\label{sss:wZ.dfn} Let us consider a neutral parameter $c$ from the main cardioid of the Mandelbrot set. Then the $\alpha$-fixed point of $\pol_c$ is neutral and has rotation number $\theta\in \R/\Z$. In other words, the polynomial $\pol_c$ is conjugate to $z\mapsto e^{2\pi i z} +z^2$. Let $\pp_{[n]}/\qq_{[n]}\approx \theta$ be the best approximates of $\theta$, where negligible levels are skipped; see~\cite{DLy26a,DLL26,Lim26} for details.

Theorem~\ref{thm:wZ} asserts that $\pol_c$ has a sequence of nested pseudo-Siegel disks 
\begin{equation}
    \label{eq:dfn:wZ^m:intro}\qquad
\wZ^{-1}\supseteq \wZ^{0}\supseteq \wZ^{[1]}\supseteq \dots \supset \wZ^{[m]}\supseteq \dots \supseteq H_{\pol_c}, \qquad \qquad \bigcap_{m\ge -1} \wZ^{[m]} =H_{\pol_c},
\end{equation}
where $H\equiv H_{\pol_c}$ is the \emph{Mother Hedgehog} (the filled postcritical set) of ${\pol_c}$ such that every $\wZ^{[m]}$ is \emph{almost invariant} up to $\qq_{[m+1]}$-iterations. The disks $\wZ^{-1}$ and $\wZ^0$ are uniformly qc over all neutral $\pol_c$.

Under the $n$th sectorial renormalization $\pol_c \mapsto f_n$, cf.~Figure~\ref{Fig:NearDegRegimIllustr}, the pseudo-Siegel disk $\wZ^{[n+m]}_{\pol_c}$ of $\pol_c$ becomes $\wZ^{[m]}_{f_n}$ of $f_n$. Consequently, every $\wZ^{[m]}$ becomes uniformly qc after applying the $m$th sectorial renormalization.

Figure~\ref{Fig:NearDegRegimIllustr}, the left loop, illustrates the interaction of $\wZ^{0},\wZ^{-1}$ with sectorial antirenormalization $f_n\mapsto f_{n-1}$. If the rotation number of $f_n$ is close to $0$, then the $\alpha$ and $\beta$ fixed points are close to each other and $\partial \wZ^0_{f_n}$ travels through the gap between $\alpha= 0$ and $\beta$. The pseudo-Siegel disk $\wZ^{-1}_{f_n}$ is obtained by adding a parabolic fjord to $\wZ^0_{f_n}$. The fjord is bounded by a dam located inside an invariant rectangle, depicted in a pencil style. We say that $\wZ^{0}_{f_n}$ is \emph{regularized} to $\wZ^{-1}_{f_n}$. Under the antirenormalization,  $\wZ^{-1}_{f_n}$ become $\wZ^0_{f_{n-1}}$, and the procedure can be repeated. If the rotation number of $f_n$ is away from $0$, then there is no regularization: $\wZ^{0}_{f_n}=\wZ^{-1}_{f_n}$. 

Informally, since antirenormalization has contracting properties, we expect that the ``non-invariance error'' of $\wZ^{[m]}$ is uniformly bounded by a geometric series. The~\cite{DLy22} justifies such a property by employing the Near-Degenerate analyses in the original plane of $\pol_c$. 

\subsubsection{$\Width_\lambda$-degeneration}\label{sss:Width.l.bnds} 
\begin{figure}[t]  \centering
   \includegraphics[width=16cm,trim={0 5 0 5},clip]{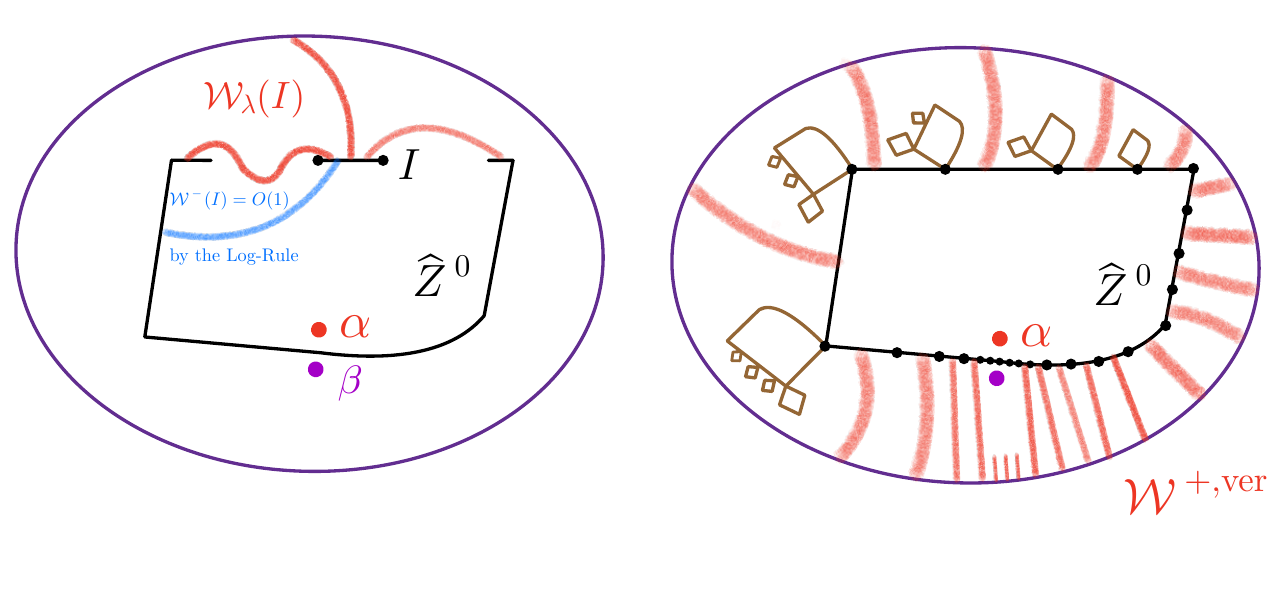}
   \caption{Left: $\Width_\lambda$-degeneration rel a combinatorial interval $I$; see~\S\ref{sss:Width.l.bnds}. The Log-Rule~\S\ref{sss:wZ.LogRule} implies that $\Width^-(I)=O(1)$; this is a key property of $\wZ^0$. Right: illustration of the Equidistribution Theorem~\S\ref{sss:Equid.tm}.} 
   \label{Fig:Wlambda_bnds}
\end{figure}

%Theorem~\ref{thm:wZ} asserts the control of the $\Width_\lambda$ degeneration parameter illustrated %in Figure~\ref{Fig:Wlambda_bnds}. 
One of the main themes in the proof of Theorem~\ref{thm:wZ} is the control of $\Width_\lambda$-degeneration illustrated in Figure~\ref{Fig:Wlambda_bnds}. Given $\wZ^{[m]}$, we can consider a combinatorial interval $I=[x, \pol^{\qq_{[m+1]}}_c]\subset \partial \wZ^{[m]}_{\pol_c}$ determined by the first return map. The associated degeneration $\Width_\lambda(I)$ is uniformly bounded unless it is dominated by pure vertical degeneration; see~\S\ref{sss:Equid.tm}.

\subsubsection{Log-Rule and $\Width_\lambda\leadsto \Width_\lambda^+$}\label{sss:wZ.LogRule} A key property of pseudo-Siegel disks $\wZ^m$ is the \emph{Log-Rule} that yields, in particular, that $\Width^-_\lambda(I)=O(1)$, where $\Width^-_\lambda(I)$ represents the degeneration inside $\wZ^m$. More broadly, the Log-Rule allows us to convert the full $\Width_\lambda$-degeneration to the outer $\Width^+_\lambda$-degeneration using various snake lemmas. In short, the well-understood inner geometry of $\wZ^m$ helps to treat $\Width_\lambda$.

The Log-Rule is natural consequence of the rotational dynamics in $\wZ^m$, see\cite[\S3]{DLy22} and has beau-bounds \cite[Theorem 3.8]{DLy22}: the error improves on shallower scales.

\subsubsection{Equidistribution Theorem and the triviality of domination}\label{sss:Equid.tm} Consider a $\psi^\bullet$-ql map of neutral type $F\colon \bU\rightrightarrows \bV$; see~\eqref{eq:dfn.F_n}, and ~\cite{DLL25} for a precise definition. Then the degeneration around pseudo-Siegel disk is equidistributed at illustrated in Figure~\ref{Fig:Wlambda_bnds}; see~\cite[Theorem 1.2]{DLL25}. In short, interval of equal length have comparable vertical degeneration, provided they lie at a level shallower than the transitional level. (Roughly, such intervals can be rotated one onto  another by the dynamics.)

The equidistribution implies the triviality of domination: most of the vertical degeneration does not hit bubble (iterated preimages of pseudo-Siegel disks) of a fixed generation $\le k$, assuming that the degeneration is sufficiently wide (rel $k$). If $F$ is a $\psi^\bullet$-ql renormalization of $G$, then the triviality of domination controls how wide families in the dynamical plane of $G$ travel through the periodic cycle of pseudo-Siegel disks of $F$.

\subsection{The Molecule renormalization}\label{ss:Mol.renorm} The $\varepsilon$-truncated Molecule $\Mol^\varepsilon$ will be defined in~\eqref{eq:dfn.Mol.eps}. In this subsection, we detail the following statement:

\begin{thm}[Uniform Molecule bounds for $\Mol^\varepsilon$]\label{thm:Mol.eps}
All parameters in $\Mol^\varepsilon$ admit uniform geometric bounds of the satellite ql or pseudo-Siegel type under the molecule renormalization. 
Consequently, the combinatorial rigidity holds in $\Mol^\varepsilon$.     
\end{thm}

\begin{figure}[t]  \centering
   \includegraphics[width=16cm,trim={0 5 0 5},clip]{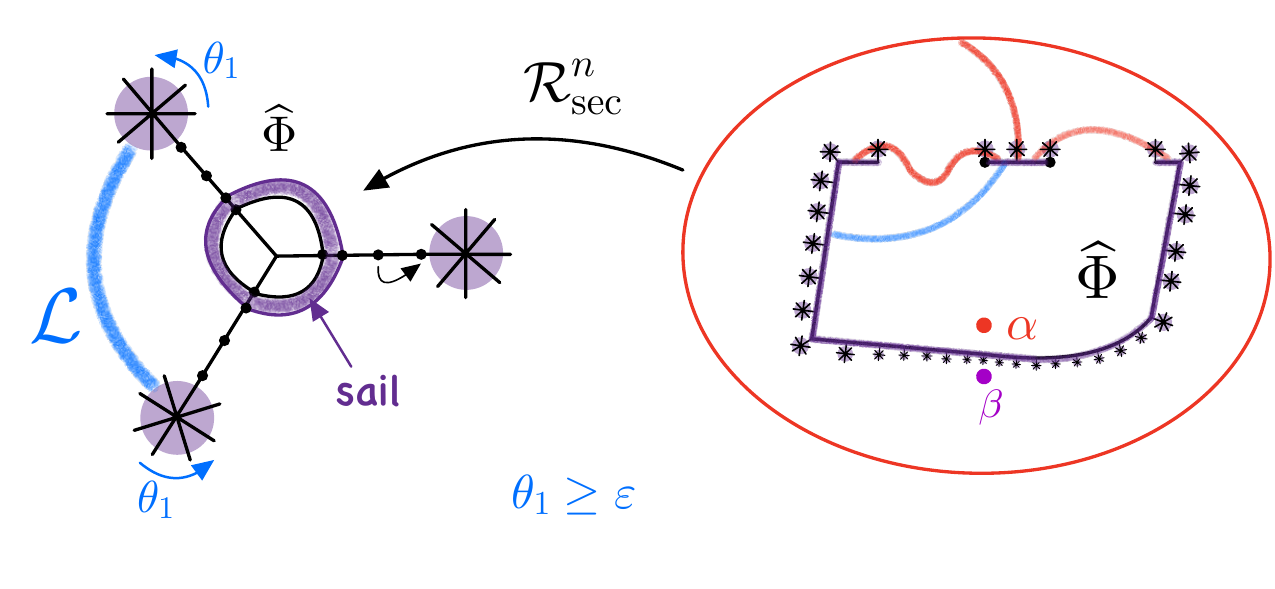}
   \caption{Illustration of the regularization of a flower $\Phi\leadsto \wPhi$. Left: $1/3$-combinatorics. 
   Right: $\pp/\qq$-combinatorics for $\qq\gg 1$. Here $\theta_1$ is the rotation number of a small (already regularized) level $1$ flower. The condition $\theta_1\ge \varepsilon$ bounds the width of $\LL$, a combinatorially invariant rectangle between small flowers, see~\S\ref{sss:Anticaulifl}. The accuracy of regularization is controlled by the width of a \emph{sail}; see~\S\ref{sss:sail}.} 
   \label{Fig:FlowersRegul}
\end{figure}

A central idea is illustrated in Figure~\ref{Fig:FlowersRegul}. All small flowers of parameters in $\Mol^\varepsilon$ have definite rotations by an angle $\ge \varepsilon$; this prevents a wide combinatorially invariant rectangle $\LL$ between neighboring level $1$ flowers. Using this, the regularization techniques are applicable; see~\S\ref{sss:wPhi}.

\subsubsection{The $\varepsilon$-truncated Molecule $\Mol^\varepsilon$}\label{sss:Mol.eps} Every hyperbolic component $\HH$ in the main Molecule $\Mol$ of the Mandelbrot set is uniquely parametrized by a sequence $(\aa_i/\bb_i)_{i\le n}$, where $n\ge 0$ and $\aa_i/\bb_i\in \Q/\Z$, representing parabolic bifurcations between the main hyperbolic component $\HH_{z^2}$ and $\HH$. Define 
\[ \rho(\HH_n) \coloneq \min_{1\le i\le n}\{\dist_{\R/\Z} (\aa_i/\bb_i,0)\},\qquad \dist_{\R/\Z} (\aa_i/\bb_i,0)\coloneqq \min\{\aa_i/\bb_i, \ 1-\aa_i/\bb_i\}.\]
For definiteness, we set $\rho(\HH_{z^2}) \coloneqq 1$.

The \emph{$\varepsilon$-truncated} Molecule is 
\begin{equation}
\label{eq:dfn.Mol.eps}
    \Mol^\varepsilon \coloneqq \overline {\bigcup_{\rho(\HH)\ge \varepsilon} \HH}\ \subset\ \Mol.
\end{equation}
We refer to $\varepsilon$ as the \emph{anti-cauliflower condition}.
\subsubsection{The anti-cauliflower condition $\theta_1\ge \varepsilon$} \label{sss:Anticaulifl} This is used to bound the width of the family $\LL$ illustrated in Figure~\ref{Fig:FlowersRegul}. Since small flowers have rotational speed $\ge \varepsilon$, after at most $1/\varepsilon$-iterates $\LL$ must be broken. Otherwise, it would cross-intersect itself.

\subsubsection{Regularization of flowers}\label{sss:wPhi} Consider $c\in \partial \Mol^\varepsilon$. The \emph{main flower} $\Phi_c$ of $p_c$ is the filled connected hull (appropriately specified) of the postcritical set of $z^2+c$ within the filled Julia set $\filled_c$ of $z^2+c$. 

The first repelling-type regularization of $\Phi_c$ is illustrated in Figure~\ref{Fig:FlowersRegul}. The flower can have additional neutral regularizations.

Pseudo-Siegel bounds control the outer geometry of $\C\setminus \Phi_c$ relative to the dynamically meaningful nest of tilings of the Carath\'eodory boundary $\partial^c\Phi_c \simeq \partial^i (\wC\setminus \Phi_c)$. Moreover, the flower $\Phi_c$ can be regularized $\Phi_c\leadsto \wPhi^{-1}_c$ so that the associated nest of tilings has bounded combinatorics. After regularization, $\wPhi^{-1}_c$ is geometrically similar to pseudo-Siegel disks as shown in Figure~\ref{Fig:FlowersRegul}, right.

\subsubsection{Sails and the Log-Rule}
\label{sss:sail} For the repelling-type regularization, the accuracy of the Log-Rule (cf.~\S\ref{sss:wZ.LogRule}) is controlled by the maximal width of \emph{sails} illustrated in Figure~\ref{Fig:FlowersRegul}, left. As in the neutral case,
the Log-Rule has beau-bounds: the error-term improves on shallower scales. The Breaking of the Sail Argument, bounds the width of a sail by the $\Width_\lambda$-deneration \S\ref{sss:Width.l.bnds}.

\subsubsection{QC Thurston equivalence}\label{sss:Triang} As a consequence of Molecule bounds stated in Theorem~\ref{thm:Mol.eps}, if two parameters $c_1,c_2\in \partial \Mol^\varepsilon$ are combinatorially equivalent then they are qc-Thurston equivalent: there is a uniformly qc map between the dynamical planes of $\pol_{c_1},\pol_{c_2}$ that is equivariant on the postcritical sets. This implies the combinatorial rigidity: $c_1=c_2$. The qc Thurston equivalence is a consequence of triangulation techniques~\cite{DLS, DLy26a,DLL26} applied to certain neighborhoods of regularized flowers.

\section{Interpolation setting: Virtual Renormalization}\label{s:virtual} 
Virtual renormalization extends the zero core-entropy setting of the Near-Degenerate Regime (\S\ref{s:zero.entropy}) to near-molecule combinatorics. Together with the positive core-entropy setting (\S\ref{positive entropy sec}), this covers all parameters on the Mandelbrot set boundary.

The main idea is to use ``virtual sets'' with slow combinatorial growth (i.e., virtual Julia sets \S\ref{sss:VirtJuliaSets} and virtual flowers \S\ref{sss:Virtflowers}), as a reference to account for the degeneration. In the limit, as combinatorics approaches the molecule, virtual sets converge to the actual forward-invariant sets.

We recognize two cases: virtual bounded-type satellite and virtual near-neutral. The former was carried out in~\cite{DKL25} in 2024-2025. It is summarized in~\S\ref{ss:Step6}.

The final case is virtual near-Neutral~\cite{DKKLL}; see~\S\ref{ss:Step7}. This is a work 
 in progress and it also completes the near-cauliflower and ghost-limb cases of the Molecule renormalization (\S\ref{sss:unif.molec}). 
With the collaboration of Alex Kapiamba and Willie Rush Lim,
we have produced a very careful and detailed outline for this case, 
and have worked out about 80\% of the arguments needed for the outline. 
We all believe that the remaining 20\% will be similar in nature.
% We believe that all the necessary arguments are at hand, % available. 
% % It will take time, however,  to check and 
% %assemble them in sufficient detail.
% but more time is needed to write them up properly. 

We detail basics of virtual renormalization in~\S\ref{ss:IBS}. 

In~\S\ref{ss:virt.para.puzzl}, we explain why the Near-Degenerate Regime can be run in a combinatorially definite neighborhood of a primitive copy using the protected version of virtual renormalization. This greatly simplifies the Rigidity Phase, \S\ref{rigidity sec}.

\begin{figure}%[H]
\includegraphics[width=13cm,trim={0 10 0 8}, clip]{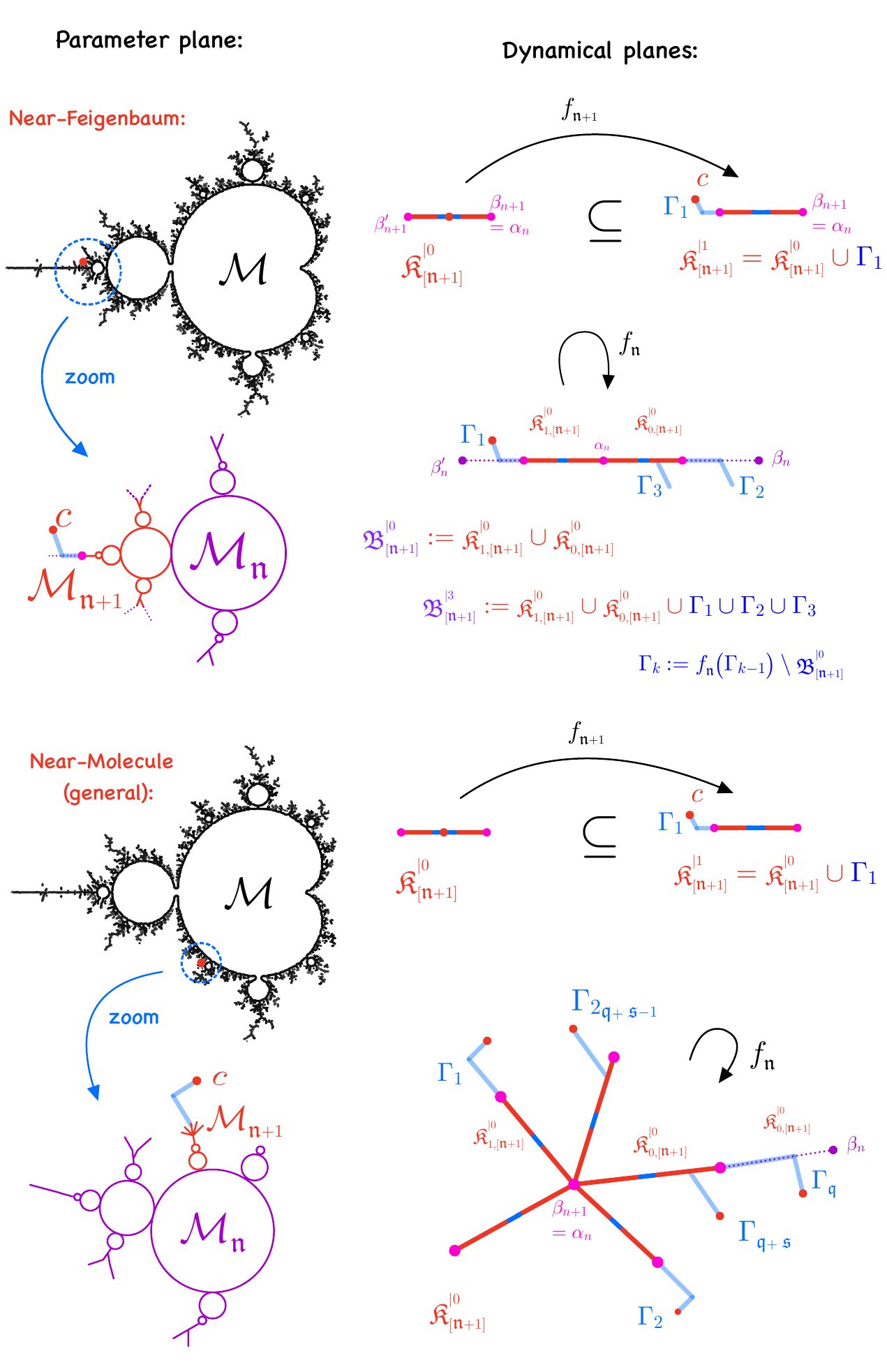}
\caption{Illustration of Virtual Renormalization. Left: small copies $\MM_{\nn}\supsetneq \MM_{\nn+1}$ are specified in~\eqref{ss:IBS}. Right: virtual Julia sets, bushes, and antennas $\Gamma_i$; see~\S\ref{sss:VirtJuliaSets}.}
\label{Fig:TransitLevel}
\end{figure}

\subsection{Initial Bifurcation Sequence and virtual renormalization}
\label{ss:IBS}
Let $c\in \MM$ be a parameter outside of any maximal satellite copy of $\MM$. There is a canonical sequence of satellite copies of $\MM$

\begin{equation}    
\label{eq:IBS}
\MM\equiv \MM^{(0)} \supsetneq \MM^{(1)}\supsetneq \dots \supsetneq \MM^{(\nn)} \supsetneq \MM^{(\nn+1)},\hspace{1cm} c\in \MM\setminus \MM^{(1)}, \qquad \nn\ge 0
\end{equation}
such that $\MM^{(m)}$ is a maximal satellite subcopy of $\MM^{(m-1)}$, $c$ is in the $1/2$-decoration of $\MM^{(\nn+1)}$, and $c$ is in a small (i.e., not the $1/2$) decoration of $\MM^{(m)}$ for all $m\le \nn$. 

The parameter $c$ is close to the main Molecule if and only if the period of $\MM^{(\nn+1)}$ is big. We have two natural sub-cases:
\begin{itemize}
    \item \emph{virtual bounded-type satellite ql}, when $\nn\gg 1$ but the relative periods of $\MM^{(s+1)}$ rel $\MM^{(s)}$ are bounded;
    \item \emph{virtual near-Neutral}, when $\nn=0$ (and the period of $\MM^{(0)}\equiv \MM^{(\nn)}$ is big).
\end{itemize}
The general virtual case is a combination of the above.

\subsubsection{Virtual Julia sets and Antennas}
\label{sss:VirtJuliaSets}

Since $c\in \MM$, the filled Julia set $\filled_{\pol_c}$ of $\pol_c$ is connected.

Consider $\MM^{(s)}$ from~\eqref{eq:IBS}. The small associated \emph{virtual Julia sets $\filled^{0|0}_i$} are the connected hulls (appropriately understood) in $\filled_{\pol_c}$ of the small Cantor Julia sets associated with the $\MM^{(s)}$. Similarly, \emph{virtual bushes} $\bush^{0|0}_i$ of level $s$ are bouquets of virtual Julia sets of level $s+1$; see Figure~\ref{Fig:TransitLevel} for illustration when $s=\nn$.

Under the first return map $f_s$ (rel $\MM^{(s)}$), bushes grow:
\begin{equation}
\label{eq:dfn.antenna}
    f_s^k(\bush^{0|0})=\bush^{0|k}\cup \Gamma_1\cup \Gamma_2\cup \dots \cup\Gamma_k,
\end{equation}
where $\Gamma_i$ are called antennas; see again Figure~\ref{Fig:TransitLevel} for illustration. 

We \emph{emphasize} that the primary difference between virtual renormalization and actual renormalization is the consideration of \emph{antennas}.

\subsubsection{Available iterations}\label{sss:avail.iterat} The number $k$ in~\eqref{eq:dfn.antenna} is bounded by $T(\MM^{(s)})$, specified so that antennas are not mapped beyond the associated $\beta$-fixed point; see again Figure~\ref{Fig:TransitLevel}. Consequently, virtual bushes should still be disjoint. The difference $T(\MM^{(s)})-k$ is called \emph{available iterations}. It indicates how much more a virtual bush can be iterated.

The number of available iterations grows exponentially fast as we pass to a shallower level $\MM^{(s)}\leadsto \MM^{(s-1)}$. In particular, the $T(\MM^{(s)})$ grows exponentially fast as $s$ decreases.

\subsubsection{The reset of the available iterations due to submergence}\label{sss:reset.antennas} If a wide family (representing degeneration) submerges into a virtual bush, then the antenna count can be reset. Assuming that the submergence also leads to amplification of the degeneration, this leads to a desire outcome.

\subsubsection{Basic idea of the virtual renormalization} Given a wide family representing degeneration, we spread it around dynamically. If the resulting degeneration is mostly vertical, then it is collected with amplification at shallower level. Otherwise, a submergence is detected and the reset of available iterations is applicable  (\S\ref{sss:reset.antennas}).

\subsubsection{Virtual flowers}
\label{sss:Virtflowers} If the relative period $\qq_{\nn+1}$ of $\MM^{(\nn+1)}$ rel $\MM^{(\nn)}$ is high, then instead of virtual bushes, we consider the associated \emph{virtual flowers} $\Phi^{0|0}$ rel $\MM^{(\nn)}$. They are the connected hull within the virtual bushes of the backward orbit of the critical point towards the $\alpha$-fixed point. The virtual flowers mimic pseudo-Siegel disks.

\begin{figure}[t]
    \centering
    \includegraphics[width=1\linewidth]{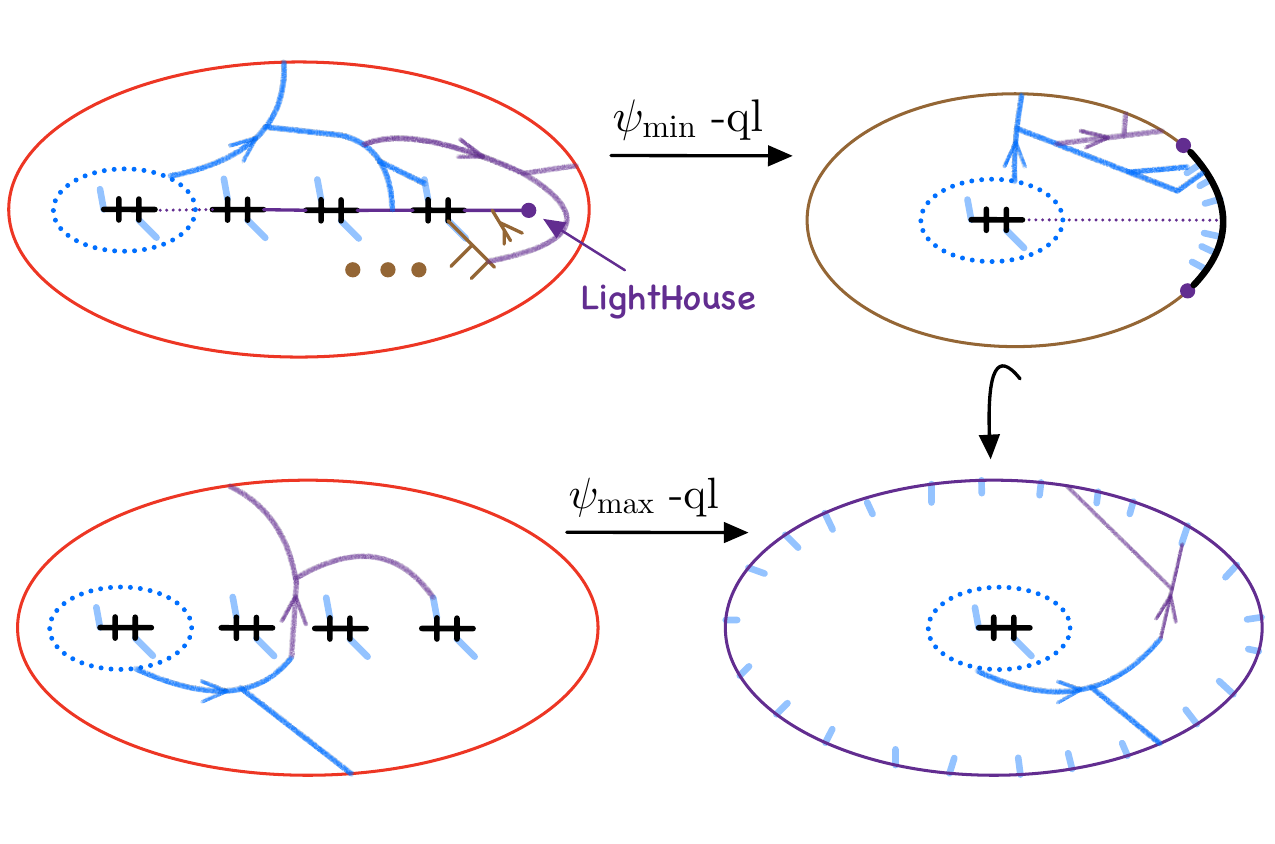}
    \caption{Two virtual renormalizations: $\psi_{\min}$-ql and $\psi_{\max}$-ql; see~\S\ref{sss:psi.min} and~\S\ref{sss:psi.max} and compare this illustration to Figure~\ref{fig:Inflation}.}
    \label{fig:psi_min_max}
\end{figure}

\subsection{Virtual QL Case}
\label{ss:Step6}
Assume $\MM_1\ni c$ is the maximal small primitive copy. Let $F_1$ be a $\psi$-ql map representing the hybrid class $c$. Assume next that $F_1$ is degenerate; i.e., $\Width(F_1)\gg 1$. As it was indicated in \S\ref{sss:PN:G_1}, the degeneration of $F_1$ can be moved along the Principal Nest to the scale of $G_1$. This is also the scale of the \emph{first} virtual bush associated with $\MM^{(\nn+1)}$. Using the ``breaking of the torrent argument'', the degeneration is re-accounted as a vertical degeneration around a virtual bush rel $\MM^{(\nn-s)}$, where $s$ is fixed but sufficiently big so that there is enough available iterations \S\ref{sss:avail.iterat}. See~\cite[\S9]{DD26} for similar definitions and arguments.

After breaking of the torrent, the argument extends a mechanism behind Theorem~\ref{thm:wZ} to the virtual setting. Two types of virtual renormalization are used; they are illustrated in Figure~\ref{fig:psi_min_max} and are briefly detailed below.

We also remark that, initially, antennas are enhanced by adding the Julia set of appropriate puzzle piece representing the scale $G_1$. If there is a reset (\S\ref{sss:reset.antennas}), then the enhancement is removed.

\subsubsection{$\psi_{\min}$-ql renormalization}
\label{sss:psi.min} This renormalization behaves quite similar to a regular $\psi$-ql renormalization illustrated in Figure~\ref{fig:Inflation}. In particular, co-antennas on the vertical boundary get \emph{erased} under dynamics.

The definition is motivated by the notion of $\psi$-puzzles~\S\ref{ss:Step2}. There are \emph{lighthouses} (in Figure~\ref{fig:Inflation}, it is the $\beta$-fixed point) so that if a path representing inflation goes around a lighthouse then it terminates at any point of the full original (non-virtual) Julia set. Before lighthouses, the inflation path ignores decorations of the original Julia set. 

The virtual $\psi_{\min}$-ql renormalization is used during the breaking of the torrent argument and for basic spreading around (i.e., roughly, when there is no substantial submergence~\S\ref{sss:reset.antennas}).

\subsubsection{$\psi_{\max}$-ql renormalization} 
\label{sss:psi.max}
This renormalization detects the full geometry of virtual Julia sets. The amplification mechanism behind Theorem~\ref{thm:MLC:Feigenb} (i.e., Items~\ref{item:NDR:sat:1} and~\ref{item:NDR:sat:2} in \S\ref{ss:QL.sat}) is extended in this setting.

\begin{figure}
    \centering
    \includegraphics[width=14cm,trim={0 40 0 -5},clip]{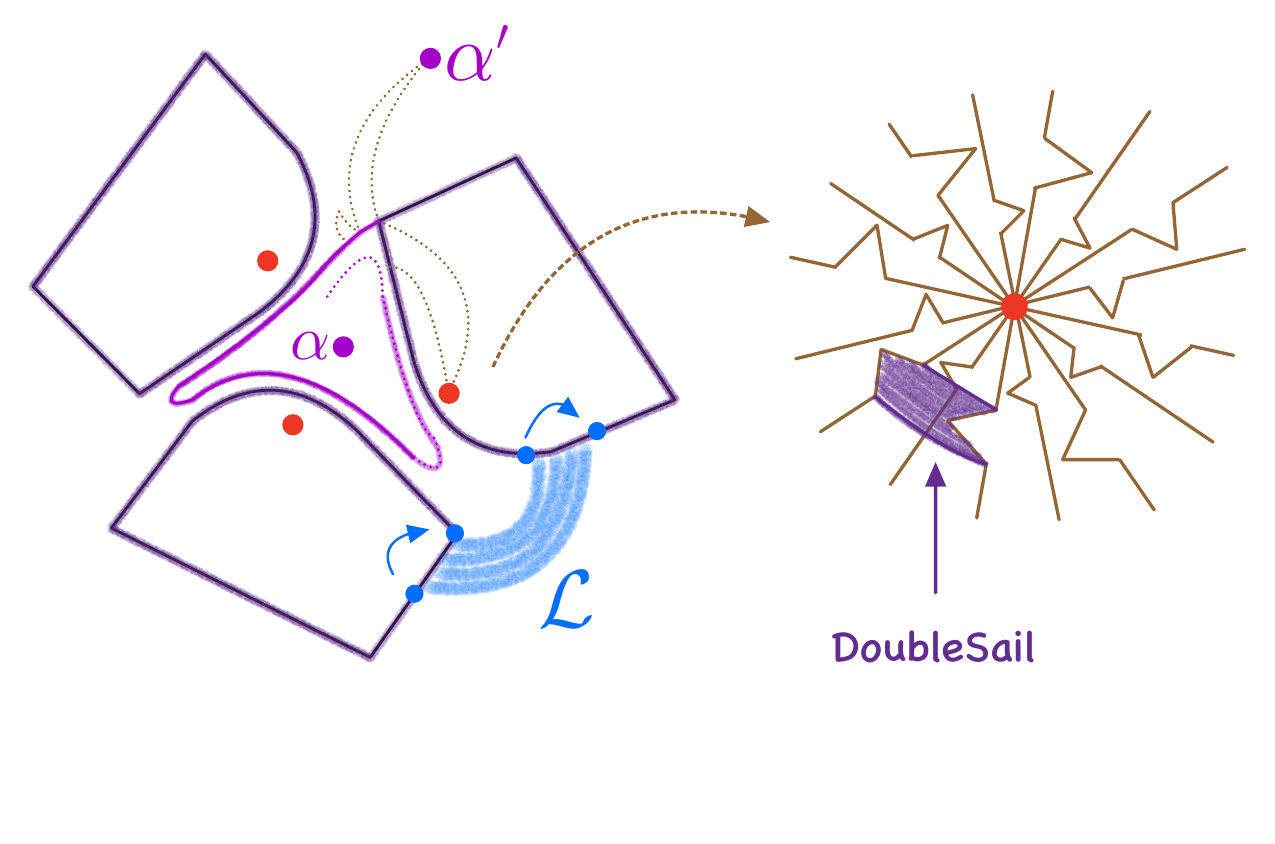}
    \caption{Illustrations to \S\ref{ss:Step7}. Left: regularization in the near-cauliflower regime; see~\S\ref{sss:reg.near_caul}. Right: the zigzag phenomenon. The width of $\mathcal L$ is bounded due to rotation; see~\S\ref{sss:FundInterv}.}
    \label{fig:virt.Neutral}
\end{figure}

\subsection{Virtual Neutral Case}
\label{ss:Step7}Here we extend the analysis of \S\ref{ss:Mol.renorm} to the virtual setting and integrate it with that in~\S\ref{ss:Step6}. Additional insight into this case is provided by \cite{KKL26} (\S\ref{ss:ndr.unbounded}) and by \cite{DLi26}.

We recall from~\S\ref{sss:VirtJuliaSets} that one primary difference is the consideration of \emph{antennas}. Figure~\ref{fig:virt.Neutral} indicates new geometric phenomena that need to be taken into account. In the virtual near-neutral case, the main scheme is the $\psi_{\min}$-ql renormalization, \S\ref{sss:psi.min}.

\subsubsection{The Zigzag Phenomenon and the double sails} The width of a single sail can be arbitrarily large, but that of a double sail should not. This is the Zigzag Phenomenon: as Figure~\ref{fig:virt.Neutral} illustrates, a branch of a flower can almost touch its neighboring branch but not the next neighboring one. (A posteriori, this is not the case for parameters in the main Molecule $\Mol$). For every $\pp/\qq$ with $\qq$ sufficiently high, Zigzag Phenomenon can occur at parts of large decorations within the $\pp/\qq$ limb that come very close to a neighbouring limb. For the $1/\qq$ limb, it is most easily observed near the dyadic tip.

The Log-Rule, see~\S\ref{sss:sail}, is controlled by the maximal width of double-sails. As before, the Log-Rule has beau-bounds: the error term improves on shallower scales. A wide double-sail implies a wide $\Width_\lambda$-degeneration at the deepest scale. Amplification of $\Width_\lambda$-degeneration is collected every time it travels to shallower neutral levels.

\subsubsection{The near-cauliflower case and fundamental intervals}\label{sss:FundInterv} In the near-cauliflower case, the degeneration is measured relative to \emph{combinatorial intervals} $J$ as illustrated in Figure~\ref{fig:virt.Neutral}. Due to rotation, there can not be invariant wide degeneration $\mathcal L$ between fundamental intervals on neighboring small flowers. This extends the argument of~\S\ref{sss:Anticaulifl}.

\subsubsection{Near-Cauliflower Regularization}\label{sss:reg.near_caul}
In the near-cauliflower case, the connected hull of the postcritical set can have a ``new'' spiral-type non-JLC illustrated in Figure~\ref{fig:virt.Neutral}, left. However, the partial postcritical set (up to the relevant first return map) has ``only neutral spiral-type'' non-JLC controlled by pseudo-Siegel bounds; see~\S\ref{sss:wZ.dfn} and Figure~\ref{Fig:NearDegRegimIllustr}.

Figure~\ref{fig:virt.Neutral} indicates how to partially regularize the connection between small pseudo-flowers and the $\alpha$-fixed point.

\subsubsection{Uniform Virtual Molecule bounds}
\label{sss:unif.molec}
Recall that $\Mol^\varepsilon$ was defined in~\eqref{eq:dfn.Mol.eps}. The difference $\Mol\setminus \Mol^\varepsilon$ consists of parameters that have near-cauliflower combinatorics and of ghost-limbs: connected components of $\Mol\setminus \Mol^0$.

Since all parameters of $\partial \Mol$ can be approximated by the near-Molecule ones, the virtual analysis of~\cite{DKKLL} extends Molecule bounds in Theorem~\ref{thm:Mol.eps} to all parameters in $\partial \Mol$.

\subsection{Protected virtual regime over a definite parapuzzle} \label{ss:virt.para.puzzl} Let us explain the following principle: if uniform ql a \emph{priori} bounds are established for a primitive copy $\MM_n$ in the Near-Degenerate regime, then the argument can also be used to establish uniform ql \emph{a priori} bounds over a combinatorially definite parapuzzle neighborhood $\Lambda_n$ of $\MM_n$. 

Let $\Lambda^0_n$ be a primary parapuzzle neighborhood of $\MM_n$. We denote by $Y^0_n$ the dynamical counterpart of $\Lambda_n$. It is a puzzle around the critical value. Let $Y_n^m\subset Y^0_n$ be the pullback of $Y^0_n$ under the $m$th iterate of the first return map. Since there are uniform bounds for the space between $Y_n^0$ and the small Julia set, the geometric difference between $Y_n^s$ and $Y_n^{s+1}$ is arbitrarily small if $s$ is sufficiently big but fixed. Namely, any point in $x\in Y_n^s\setminus Y_n^{s+1}$ can be connected by an arc $\gamma_x\subset Y_n^s\setminus Y_n^{s+1}$ to $\partial Y_n^{s+1}$ such that there is a sufficiently wide rectangle $\XX\subset  Y_n^{10}$ grounded at $\partial Y_n^{s+1}$ and enclosing $\gamma_x$. 

From the viewpoint of the Near-Degenerate Regime, cf. \cite[Lemma 5.8]{DLy22}, the puzzles $ Y_n^{s+1}$ and $ Y_n^{s}$ are equivalent. Set $\Lambda_n\equiv \Lambda^s_n$ to be the parameter counterpart of $Y^s_n$. By adding $Y_n^{s}$ and its backward orbit to the filled Julia set of $c\in \Lambda_n$, we construct the associated \emph{protected virtual Julia set}. 

All arguments in the Near-Degenerate regime require fewer than $\pp_n$ iterates to amplify the degeneration, where $\pp_n$ is the period of $\MM_n$. Since $\MM_n$ is primitive, the positivity of entropy prevents the degeneration from being accounted at a deeper scale than that of $ Y_n^ {s+1}$. Since the protection is stable up to $\sim\pp_n$ iterates, the near-Degenerate Regime yields uniform ql \emph{a priori} bounds over $\Lambda_n$.

\section{Rigidity}\label{rigidity sec}

There are two known ways of proving rigidity:
by a Pullback Argument and by a Phase-Parameter Relation.
We suggest a shortcut version exploiting both.

\subsection{Eventually Satellite Case}\label{ss:Event.sat} This reduces to the case when an infinitely renormalizable parameter is in the main Molecule $\Mol$ of the Mandelbrot set. 

Molecule bounds for $\Mol^\varepsilon$ are stated in Theorem~\ref{thm:Mol.eps}. 
With the development of the Virtual Near-Molecule Renormalization in~\S\ref{sss:unif.molec}, the Molecule bounds for $\Mol^\varepsilon$ 
are promoted to the boundary of the full Molecule $\Mol$.

By~\S\ref{sss:Triang}, if two parameters $c_1,c_2\in \partial \Mol$ are combinatorially equivalent, then the associated maps $\pol_{c_1}, \pol_{c_2}$ are qc Thurston equivalent. Applying the Pullback Argument, we obtain a qc conjugacy between $\pol_{c_1}, \pol_{c_2}$.

Since the boundary of the Mandelbrot set $\partial \MM\ni c_1,c_2$ is qc rigid, we obtain $c_1=c_2$. Therefore, every combinatorial class of $\Mol$ is trivial.

\subsection{Infinitely many primitive levels} In this case, we have a nested intersection $\mathcal C=\bigcap_{n\ge 1} \MM_n$ as in~\eqref{eq:MM_n.inters} of primitive small copies $\MM_n$. 

By~\S\ref{ss:virt.para.puzzl}, each $\MM_n$ has a combinatorially definite parapuzzle neighborhood $\Lambda_n$ with ql \emph{a priori} bounds.  We now use the Phase-Parameter Relation in ql families
\cite{Lyu00,ALS} to transfer the dynamical bounds to the parameter plane.
It provides us with a definite space in $\Lam^n$ around each $\MM_n$. Consequently, the diameter of the $\MM_n$ shrinks. 

Moreover, this argument also yields \cite[Conjecture 1.2]{DLL25}: the main hyperbolic component $\HH_n$ of $\MM_n$ has bounded geometry with the correct area:
\[\text{Area}(\HH_n)\ \asymp \ (\diam \MM_n)^2.\]

Consequently, the zero-area problem for the Mandelbrot set boundary reduces to a pure satellite case. See Item~\ref{item:intro.b} in \S\ref{s:MLC.road} for an approach to handle the pure satellite case.

\bibliographystyle{alpha}
 
% {\small \bibliography{bibliography}}

\end{document}